\documentclass[11pt]{amsart}

\usepackage{amsmath, amssymb, amsthm}
\usepackage{xcolor}
\usepackage[expansion=false]{microtype}
\calclayout
\usepackage{enumitem}
\usepackage{booktabs}
\usepackage{array}
\usepackage{xurl}
\usepackage{hyperref}
\hypersetup{pdftitle={Legendrian Varieties of Codegree Four, the Curvature Quartic and Freudenthal Triple Systems},
  pdfauthor={Yun-Gang Ye},
  pdfsubject={December 8, 2026},
  pdfkeywords={Legendrian variety, codegree, dual variety, subadjoint variety, Freudenthal triple system, cubic form,
  one apparent double point, curvature quartic}}

\makeatletter\def\@captionfont{\normalfont\small}\makeatother

\newtheorem{theorem}{Theorem}[section]
\newtheorem{proposition}[theorem]{Proposition}
\newtheorem{lemma}[theorem]{Lemma}
\newtheorem{corollary}[theorem]{Corollary}

\newtheorem*{theoremA}{Theorem 1}
\newtheorem*{theoremB}{Theorem 3}
\newtheorem*{theoremC}{Theorem 2}
\theoremstyle{definition}
\newtheorem{definition}[theorem]{Definition}
\newtheorem{remark}[theorem]{Remark}

\newcommand{\CC}{\mathbb{C}}
\newcommand{\RR}{\mathbb{R}}
\newcommand{\ZZ}{\mathbb{Z}}
\newcommand{\HH}{\mathbb{H}}
\newcommand{\PP}{\mathbb{P}}
\newcommand{\OO}{\mathcal{O}}
\newcommand{\Gr}{\mathrm{Gr}}
\newcommand{\codeg}{\operatorname{codeg}}
\newcommand{\Hess}{\operatorname{Hess}}
\newcommand{\mult}{\operatorname{mult}}
\newcommand{\LC}{\mathrm{LC}}
\newcommand{\adp}{\operatorname{adp}}
\newcommand{\Sec}{\operatorname{Sec}}
\newcommand{\Hilb}{\operatorname{Hilb}}

\title[Legendrian varieties of codegree four]
{Legendrian Varieties of Codegree Four,\\ the Curvature Quartic and Freudenthal Triple Systems}

\author{Yun-Gang Ye}
\address{Associate Research Professor, Duke University, NC 27705, USA}
\email{david.ye@duke.edu}

\date{December 8, 2026}

\begin{document}
\begin{abstract}
We show that a single number characterizes the subadjoint varieties: they are exactly the irreducible Legendrian varieties $X\subset\PP^{2n+1}$ whose dual variety
is a quartic hypersurface. Neither smoothness nor homogeneity of $X$ is assumed, and four is the smallest possible degree. This settles, for Legendrian varieties, a
question of Zak on the varieties of codegree four. The proof rebuilds the symmetry from the equation: codegree four forces the quartic to satisfy Freudenthal's
identity, and the resulting triple system produces a simple Lie algebra of which $X$ is the subadjoint variety. Hence these Legendrian varieties correspond
one-to-one to the Wolf spaces other than quaternionic projective spaces and Grassmannians of $2$-planes, and the quartic is the quaternionic Weyl curvature of the
Wolf space. Our second main result is an inequality: the codegree of a smooth, irreducible Legendrian variety other than a linear space is at most four times its
number of apparent double points. So the subadjoint varieties are also exactly the smooth Legendrian varieties with one apparent double point. As a consequence, a
contact Fano manifold with $b_{2}=1$, other than a projective space, whose variety of minimal rational tangents is irreducible, is homogeneous if and only if that
variety has codegree four. This turns the conclusion of the LeBrun--Salamon conjecture into a numerical property of one Legendrian variety.
\end{abstract}
\maketitle

\section{Introduction}
\label{sec:intro}

\enlargethispage{2pt}\emph{Conventions.} We work over $\CC$. For a projective variety $X\subset\PP^{N}$, the \emph{dual variety} $X^{*}\subset\PP^{N*}$ is the
closure of the set of hyperplanes tangent to $X$ at its smooth points, and the \emph{codegree} of $X$ is $\codeg X=\deg X^{*}$, whether or
not $X^{*}$ is a hypersurface, as in \cite{Zak04}. The \emph{secant variety} $\Sec(X)$ is the closure of the union of the secant lines
of $X$. For $X$ irreducible of dimension $n$, \emph{Zak's secant defect} is $\delta(X)=2n+1-\dim\Sec(X)$ \cite{Zak93}, and $X$ is
\emph{secant non-defective} if $\delta(X)=0$. For $X^{n}\subset\PP^{2n+1}$, the case of this paper, this means $\Sec(X)=\PP^{2n+1}$.

\subsection{Legendrian and subadjoint varieties}
\label{sec:setting}

Let $V$ be a symplectic vector space of dimension $2n+2$, with form $\omega$. The projective space $\PP(V)=\PP^{2n+1}$ is a contact
manifold. For a subspace $U\subset V$, let $U^{\omega}=\{v\in V:\omega(u,v)=0\text{ for all }u\in U\}$ be its symplectic complement;
$U$ is \emph{Lagrangian} if $U^{\omega}=U$. For $p\in\PP(V)$, $\hat p\subset V$ denotes the line over $p$, and also a vector spanning it. The
contact hyperplane at $p$ is $\PP(\hat p^{\omega})$, the kernel of $\omega(\hat p,\cdot)$. A subvariety $X\subset\PP(V)$ is \emph{Legendrian} if it has
pure dimension $n$ and, at each smooth point $p$, the embedded tangent space $\hat T_{p}\hat X\subset V$ of its cone $\hat X$ is Lagrangian.
Its \emph{tangent variety} is $\tau(X)=\overline{\bigcup_{p}\PP(\hat T_{p}\hat X)}$, the union over the smooth points. The symplectic form
identifies $\PP(V)$ with $\PP(V^{*})$, $P\mapsto\omega(P,\cdot)$, and since the tangent spaces are Lagrangian, a hyperplane
$\omega(P,\cdot)$ is tangent to $X$ at $p$ exactly when $P\in\hat T_{p}\hat X$; so this linear identification maps $\tau(X)$ onto
$X^{*}$, whether or not $X$ is smooth (for smooth $X$ see \cite[Prop.~17]{LM07}).

\emph{Subadjoint varieties.} Let $\mathfrak g$ be a complex simple Lie algebra and $G$ its adjoint group. The \emph{adjoint variety} of
$\mathfrak g$ is the closed $G$-orbit $Z\subset\PP(\mathfrak g)$, the orbit of the line spanned by a highest root vector $e_{\theta}$
\cite{Bea98}. Grade $\mathfrak g=\bigoplus_{j=-2}^{2}\mathfrak g_{j}$ by the coroot $\theta^{\vee}$; this is the \emph{contact grading},
with $\dim\mathfrak g_{\pm2}=1$. Let $G_{0}\subset G$ be the centralizer of $\theta^{\vee}$, and $H\subset G_{0}$ the connected subgroup whose
Lie algebra is the centralizer of $\mathfrak{sl}_{2}(\theta)=\langle e_{\theta},\theta^{\vee},e_{-\theta}\rangle$. The bracket
$\mathfrak g_{-1}\times\mathfrak g_{-1}\to\mathfrak g_{-2}\cong\CC$ makes $V:=\mathfrak g_{-1}$ a symplectic $H$-module of dimension
$2n+2$, and $\PP(V)$ is the projectivized contact hyperplane of $Z$ at $z=[e_{\theta}]$.

\emph{Types $A$ and $C$.} The simple Lie algebras of type $A$ are the $\mathfrak{sl}_{m}(\CC)$, and those of type $C$ the
$\mathfrak{sp}_{2m}(\CC)$; with $\dim V=2n+2$, they are $\mathfrak{sl}(U)$, $\dim U=n+3$, and $\mathfrak{sp}(W)$, $\dim W=2n+4$. In both, there is no
subadjoint variety in the sense of Definition~\ref{def:subadjoint} below. For $\mathfrak g=\mathfrak{sp}(W)$, $Z$ is the projective space $\PP(W)\cong\PP^{2n+3}$ with its standard contact structure, whose
contact line bundle is $L=\OO(2)$ (\S\ref{sec:flatmodel}). So $Z$ contains no curves of $L$-degree one, and the VMRT, the variety of tangent directions of the lines of $Z$ through $z$, is empty; equivalently, the variety of Kaji and Yasukura of
\S\ref{sec:curvproof} is empty. Moreover $H=\mathrm{Sp}(V)$, with $V\subset W$ the symplectic complement of the hyperbolic plane $\langle e_{1},f_{1}\rangle$ on which
$\mathfrak{sl}_{2}(\theta)$ acts, is transitive on $\PP(V)$, so the only closed $H$-orbit is $\PP(V)$ itself. For $\mathfrak g=\mathfrak{sl}(U)$,
$Z=\PP(T^{*}\PP(U))=\{(p,h)\in\PP(U)\times\PP(U^{*}):p\in h\}$, and $\mathrm{Lie}(H)\cong\mathfrak{gl}_{n+1}$ acts on $V=\CC^{n+1}\oplus(\CC^{n+1})^{*}$
with two irreducible summands, both Lagrangian. The lines of $Z$ through $z$ are the lines through $z$ in the fibres of the two projections, and the
VMRT is the union of the two disjoint Lagrangian linear spaces $\PP(\CC^{n+1})$ and $\PP((\CC^{n+1})^{*})$. These adjoint varieties are the twistor
spaces of $\HH P^{n+1}$ and $\Gr_{2}(\CC^{n+3})$ (Section~\ref{sec:QK}), the second with $b_{2}(Z)=2$. Types $A$ and $C$ are excluded throughout.

\begin{definition}
\label{def:subadjoint}
Let $\mathfrak g$ be simple, not of type $A$ or $C$. Then $H$ acts irreducibly on $V$ (case by case from Table~\ref{tab:magic}: $V$ is
$S^{3}\CC^{2}$, $\CC^{2}\otimes\CC^{n+1}$, or the representation of dimension $14$, $20$, $32$ or $56$ of $Sp_{6}$, $SL_{6}$, $Spin_{12}$ or $E_{7}$), and the \emph{subadjoint variety} of $\mathfrak g$ is
the closed $H$-orbit $X_{z}\subset\PP(V)\cong\PP^{2n+1}$, the orbit of a highest weight line. It is the variety of tangent directions at $z$
of the lines of $Z\subset\PP(\mathfrak g)$ through $z$, the \emph{variety of minimal rational tangents} (VMRT) of $Z$ \cite{LM07},
\cite[Def.~1.1]{Hwa24}.
\end{definition}

Table~\ref{tab:magic} lists the subadjoint varieties, together with the Wolf spaces of Section~\ref{sec:QK}. Each is a smooth, irreducible,
linearly nondegenerate Legendrian variety of dimension $n$, homogeneous under $H$ \cite{LM07}; conversely, an irreducible Legendrian variety that is
not a linear space and is homogeneous under its group of linear automorphisms is subadjoint \cite[Thm.~5.11]{Buc06}, \cite[\S1]{Hwa24}. Its cubic form at a point
(Section~\ref{sec:osc}) is the norm $N$ of a semisimple cubic Jordan algebra $J$ \cite[Cor.~26]{LM07}, \cite[Prop.~3.1]{Hwa24}, and the
subadjoint variety is the closure of the cubic Veronese image $x\mapsto[1:x:x^{\#}:N(x)]$ of $J$, with $x^{\#}$ the adjoint
\cite[(4.3), Prop.~4.4]{Muk98}, \cite[\S5]{LM01}, \cite[Thm.~D]{KY04}. The adjoint is defined by $\mathrm{Tr}(x^{\#},y)=dN_{x}(y)$ for all $y\in
J$, where $\mathrm{Tr}$ is the trace form of $J$; thus $x^{\#}=N(x)\,x^{-1}$ for invertible $x$, and for $J=\mathrm{Sym}_{3}(\CC)$ or $M_{3}(\CC)$,
where $N=\det$, $x^{\#}$ is the adjugate matrix. 

\begin{table}[tbp]
\centering
\small
\setlength{\tabcolsep}{2.5pt}
\renewcommand{\arraystretch}{1.3}
\makebox[\textwidth][c]{\begin{tabular}{llcll}
\toprule
$\mathfrak g$ & Wolf space & $n$ & $X_{z}\subset\PP(V)$ & cubic form $F_{p}$\\
\midrule
$\mathfrak g_{2}$ & $G_{2}/SO(4)$ & $1$ & $v_{3}(\PP^{1})\subset\PP^{3}$ & $x^{3}$\\
$\mathfrak{so}_{n+5}$ & $\widetilde{\Gr}_{4}(\RR^{n+5})$ & $n$ & $\PP^{1}\times \mathbb{Q}^{n-1}\subset\PP^{2n+1}$ & $x_{1}\,q(x')$\\
$\mathfrak f_{4}$ & $F_{4}/Sp(3)Sp(1)$ & $6$ & $\mathrm{LG}(3,6)\subset\PP^{13}$ & $\det$ on $\mathrm{Sym}_{3}$\\
$\mathfrak e_{6}$ & $E_{6}/SU(6)Sp(1)$ & $9$ & $\Gr(3,6)\subset\PP^{19}$ & $\det$ on $M_{3}$\\
$\mathfrak e_{7}$ & $E_{7}/Spin(12)Sp(1)$ & $15$ & $\mathbb S_{6}\subset\PP^{31}$ & $\mathrm{Pf}$ on $\Lambda^{2}\CC^{6}$\\
$\mathfrak e_{8}$ & $E_{8}/E_{7}Sp(1)$ & $27$ & $E_{7}/P_{7}\subset\PP^{55}$ & $\det$ on $J_{3}(\mathbb O)$\\
\bottomrule
\end{tabular}}
\caption{The subadjoint varieties $X_{z}$, their cubic forms at a point, and the corresponding Wolf spaces of dimension $4(n+1)$. For
$\mathfrak{so}_{n+5}$, $n\ge2$, $V=\CC^{2}\otimes\CC^{n+1}$, $x=(x_{1},x')\in\CC\oplus\CC^{n-1}$ and $q$ is a nondegenerate quadratic form;
$\mathbb S_{6}$ is a component of $OG(6,12)$. The Wolf spaces of types $C$ and $A$, $\HH P^{n+1}$ and $\Gr_{2}(\CC^{n+3})$, have no subadjoint
variety.}
\label{tab:magic}
\end{table}

\subsection{The main results}
\label{sec:mainintro}

A subadjoint variety has codegree four: its dual variety is a quartic hypersurface (Proposition~\ref{prop:jordan}; for the four
exceptional ones see also \cite[Prop.~5.8]{LM01}, and for $\mathfrak g_{2}$ and $\mathfrak{so}_{n+5}$ \cite[(3.6), Ex.~3.8]{Muk98}). Landsberg
and Manivel remarked that it is unusual for a smooth variety to have a dual variety of degree four and asked for the classification of such
varieties \cite[remark after Prop.~5.8]{LM01}. Zak, who classified the smooth varieties of codegree at most three
\cite[Thm.~3.5]{Zak04}, expected that the smooth varieties of codegree four can be classified, and that their
``main series'' is formed by the homogeneous Legendrian varieties \cite[Remark~3.6]{Zak04}. This classification is still open; the codegree of the variety of
minimal rational tangents of a Fano manifold also governs the positivity of its tangent bundle, as shown by Fu and Liu \cite{FL22}. Our main result answers the question for Legendrian
varieties, without assuming smoothness.

\begin{theoremA}
Let $X\subset\PP^{2n+1}$, $n\ge1$, be an irreducible Legendrian variety, not a linear space. Assume either
\begin{enumerate}
\item[(a)] $X$ is smooth, or
\item[(b)] its dual variety is a hypersurface.
\end{enumerate}
Then $\codeg X\ge4$, with equality if and only if $X$ is a subadjoint variety. In particular, if $\codeg X=4$ then $X$ is
smooth.
\end{theoremA}

The main point is the equality case, ``codegree four $\Rightarrow$ subadjoint''. In case~(b) smoothness is not assumed: the proof places $X$ inside the
variety of Kaji and Yasukura \cite{KY04}, which is smooth. Case~(a) is a special case of~(b): a smooth Legendrian variety that is not a linear
space has a hypersurface as dual variety (Lemma~\ref{lem:dualdefect}). In case~(b), $X$ is automatically linearly nondegenerate
(Lemma~\ref{lem:dualdefect}(1)). For curves that are not lines, (b) always holds; for singular $X$, linear nondegeneracy does not imply~(b) in general, as an
example with $n=5$ shows (Remark~\ref{rem:perazzo}). In particular, an irreducible, linearly nondegenerate Legendrian curve in $\PP^{3}$, possibly
singular, has codegree at least four, with equality only for the twisted cubic. For smooth $X$ the equality case can also be derived from known
results, combining Proposition~\ref{prop:semicont} and Corollary~\ref{cor:mlt} with the theorem of Etingof, Kazhdan and Polishchuk on cubic forms and
Hwang's recognition theorem (Remark~\ref{rem:secondproof}). What is new is a proof that uses neither, through Freudenthal triple systems and the
varieties of Kaji and Yasukura; the singular case~(b); and Theorem~2 below.

By case~(a), a smooth, irreducible, linearly nondegenerate variety $X^{n}\subset\PP^{2n+1}$ of codegree four is a subadjoint variety if and
only if it is Legendrian for some symplectic form on its ambient space.

In dimensions one, two and three the smooth, irreducible Legendrian varieties of codegree four are therefore the twisted cubic, $\PP^{1}\times\PP^{1}$
embedded by $\OO(1,2)$, and $\PP^{1}\times\PP^{1}\times\PP^{1}$ (Corollary~\ref{cor:lowdim}). The Legendrian condition cannot be
dropped: the rational normal scroll $S(1,3)\subset\PP^{5}$ is smooth, nondegenerate and of codegree four, but Legendrian for no symplectic
form (Remark~\ref{rem:questions}).

\emph{One apparent double point.} When $X^{n}\subset\PP^{2n+1}$ is secant non-defective, the number of secant lines through a
general point is finite; it is the number of \emph{apparent double points} $\adp(X)$, and $X$ is called an OADP variety when $\adp(X)=1$
\cite{CMR}. The subadjoint varieties are OADP varieties: in the notation of \cite[Exs.~2.1, 2.4, 2.9]{CMR} they are the rational normal cubic, the Edge
varieties $E_{n,2n}\cong\PP^{1}\times\mathbb Q^{n-1}$, and the Lagrangian Grassmannians over the composition algebras; for the exceptional ones a point off the
quartic hypersurface lies on a unique secant line \cite{KY04}, \cite[Prop.~8.16]{LM06}. The second main result is an inequality, which gives the converse
(Corollary~\ref{cor:OADP}); it is proved by writing down a form of degree $4\adp(X)$ from the chords of $X$.

\begin{theoremC}
Let $X\subset\PP^{2n+1}$, $n\ge1$, be a smooth, irreducible Legendrian variety, not a linear space. Then $\codeg X\le4\adp(X)$.
\end{theoremC}

\begin{corollary}[OADP Legendrian varieties]
\label{cor:OADP}
For a smooth, irreducible Legendrian variety $X\subset\PP^{2n+1}$, $n\ge1$, not a linear space, the following are equivalent:
\begin{enumerate}
\item $X$ is a subadjoint variety;
\item $X^{*}$ is a quartic hypersurface;
\item $X$ has one apparent double point.
\end{enumerate}
\end{corollary}

So, among smooth Legendrian varieties, the subadjoint varieties are characterized by either of two numerical invariants, the codegree and the
number of apparent double points. Pirio and Russo show that the varieties $X^{n}\subset\PP^{2n+1}$ that are three-rationally connected by twisted cubics are the twisted cubics
over cubic Jordan algebras \cite{PR}; among these, the smooth ones are the subadjoint varieties \cite[Cor.~26]{LM07}. Corollary~\ref{cor:OADP}
is a classification of the same kind, with the Legendrian condition in place of three-rational connectedness. Theorem~2 itself is not a
classification: it is an inequality, valid for every smooth Legendrian variety, between the degree of the tangent variety and the secant degree, of the kind
studied in \cite{HGR}.

\emph{The quaternionic-K\"ahler interpretation.} The Wolf spaces are the compact quaternionic-K\"ahler symmetric spaces, one for each compact
simple Lie group \cite{Wolf65}. The curvature of a quaternionic-K\"ahler manifold has a part $R_{E}$, the quaternionic Weyl curvature, which
is a totally symmetric quartic form; read at a point $z$ of the twistor space it becomes a quartic form $W_{z}$ on the contact hyperplane
$L^{\perp}_{z}$, the \emph{curvature quartic} (Section~\ref{sec:QK}). For a Wolf space, classical arguments show that $W_{z}$ is a nonzero
multiple of the equation of the dual variety of the VMRT (Proposition~\ref{prop:magicquartic}). Theorem~1 reverses this.

\begin{theoremB}[Wolf spaces and Legendrian varieties of codegree four]
Let $(V,\omega)$ be a symplectic vector space of dimension $2n+2$, $n\ge1$. Sending a Wolf space $M$ to the VMRT $X_{z}$ of its twistor
space at a point, with $L^{\perp}_{z}$ identified with $V$ by a conformal symplectic isomorphism, gives a bijection
\[
\begin{array}{c}
\{\text{Wolf spaces of dimension }4(n+1)\\
\text{other than }\HH P^{n+1},\ \Gr_{2}(\CC^{n+3})\}/\text{isometry and scale}\\[2pt]
\big\Updownarrow\\[2pt]
\{\text{irreducible Legendrian }X\subset\PP(V)\\
\text{whose dual variety is a quartic hypersurface}\}/\mathrm{CSp}(V).
\end{array}
\]
Under it, the curvature quartic $W_{z}$ of $M$ is a nonzero multiple of the equation of $X_{z}^{*}$.
\end{theoremB}

In words: the curvature of a Wolf space, read at a point of its twistor space, is the equation of the dual variety of a Legendrian variety
of codegree four, and every irreducible Legendrian variety whose dual variety is a quartic hypersurface arises in
this way. Theorem~3 adds no input beyond Theorem~1: it combines it with the classical correspondence between Wolf spaces, simple Lie algebras and
subadjoint varieties, and with the identification of the curvature in Proposition~\ref{prop:magicquartic}. The inverse map is constructed in the
proof of Theorem~1: from $X$ alone it builds the Lie algebra of the Wolf space. So a single quartic appears in four guises: the equation of
the dual variety $X^{*}$, the quartic norm of the Freudenthal triple system built from $X$ (Proposition~\ref{prop:F4}), Freudenthal's quartic
invariant, whose zero set is the largest of the varieties of Kaji and Yasukura \cite{KY04}, and the curvature quartic of the Wolf space
(Section~\ref{sec:QK}). On the Legendrian side, it is detected by two numerical invariants, the codegree and the number of apparent double
points (Corollary~\ref{cor:OADP}).

As an application, a contact Fano manifold of Picard number one, other than a
projective space, whose VMRT at a general point has no linear component and a quartic hypersurface as dual variety is homogeneous, and when the
VMRT is irreducible, homogeneity is equivalent to one apparent double point (Corollary~\ref{cor:contactfano}). Let $M$ be a positive quaternionic-K\"ahler manifold other than $\HH P^{n+1}$ and $\Gr_{2}(\CC^{n+3})$, so that its twistor space $Z$ has
$b_{2}(Z)=1$ \cite{LS94} and is not a projective space. Then either property of the VMRT at a general point, the second when the VMRT is
irreducible, implies that $M$ is a Wolf space, as the twistor space determines $M$ up to homothety \cite[Prop.~4]{LeB93}. This is a reduction of the LeBrun--Salamon conjecture \cite{LS94} to a property of one Legendrian
variety, not a proof of it (Remark~\ref{rem:LSreduction}); the proofs of the conjecture recently proposed (\S\ref{sec:lebrungen}) are not used. These are consequences; the subject of the paper is the classification of Legendrian
varieties with special projective invariants.

\emph{Earlier characterizations.} Several characterizations of the subadjoint varieties among Legendrian varieties are known: by smoothness of
the osculating variety $X_{F}$ \cite[Cor.~26]{LM07}, which rests on \cite{EKP} (see also \cite[Cor.~1.4]{Ye26b}); by the smoothness of a compactification of the
quasi-homogeneous contact manifold attached to the cubic form \cite[Prop.~6]{HM10}; and by the third fundamental form or the isotropy
representation \cite[Thms.~1.2, 1.3]{Hwa24}. These assume that $X$ is smooth, and start from the cubic form or from automorphisms of $X$. The input of Theorem~1 is the single
numerical invariant $\codeg X=4$, and homogeneity and smoothness are outputs. For smooth $X$ the same input also leads to the subadjoint varieties
through the theorem of Etingof, Kazhdan and Polishchuk and Hwang's recognition theorem (Remark~\ref{rem:secondproof}); the proof given here uses
neither, and also covers singular $X$. Corollary~\ref{cor:OADP}
replaces the codegree by the number of apparent double points, a secant invariant.

\subsection{Outline of the proofs}
\label{sec:proofsintro}

Here is a high-level outline of the proofs: items (1)--(5) concern Theorem~1, and item (6) Theorem~2.
\begin{enumerate}
\item \emph{Osculating degeneration} (Section~\ref{sec:charts}). In Darboux coordinates centred at a general point $p$, $X$ is the $1$-graph
of a generating function whose Taylor cubic is the cubic form $F=F_{p}$ of $X$. A weighted dilation, which rescales the contact form,
degenerates $X$ to the osculating Legendrian variety $X_{F}$, the closure of the $1$-graph of $F$, and the codegree can only drop:
$\codeg X_{F}\le\codeg X$ (Proposition~\ref{prop:semicont}).
\item \emph{The dual variety of $X_{F}$} (Section~\ref{sec:dualchart}). The tangent variety $\tau(X_{F})$ is a cylinder over a
weighted homogeneous hypersurface $\Gamma$ (Proposition~\ref{prop:cylinder}), and $\codeg X_{F}\ge4$, with equality exactly when the
tangent cone of $\tau(X_{F})$ at $p$ is the contact hyperplane $\mathcal H_{p}$ counted twice (Proposition~\ref{prop:leaf}).
\item \emph{The tangent cone of $X^{*}$} (Lemma~\ref{lem:TCX}). If $\codeg X=4$, the lowest weight part of the equation $Q_{X}$ of
$X^{*}\cong\tau(X)$ is that of $X_{F}$, so $6\,Q_{X}(\hat p,\hat p,v,w)=\kappa\,\omega(\hat p,v)\,\omega(\hat p,w)$ with $\kappa\ne0$.
\item \emph{Freudenthal's identity} (Propositions~\ref{prop:I1}, \ref{prop:F4}). Differentiating this relation along $X$ with a moving frame,
and dividing by the irreducible $Q_{X}$, gives Freudenthal's identity: $(V,\omega,Q_{X})$ is a Freudenthal triple system.
\item \emph{The Lie algebra} (Theorem~\ref{thm:curv}). The triple system builds a simple Lie algebra $\mathfrak g$ with a contact grading and
$\mathfrak g_{\pm1}\cong V$. This is the construction of Freudenthal \cite{Fre54} and Elduque \cite[Thms.~4.4, 4.7]{Eld07}; geometrically it is
Cartan's reconstruction of the quaternionic symmetric space of $\mathfrak g$ from its curvature on $V\otimes\CC^{2}$
(Remark~\ref{rem:discriminant}), and Mukai's construction from the discriminant \cite{Muk98}. The relation in (3) says that $X$ lies in the variety $\mathcal F\subset\PP(V)$ of Kaji and Yasukura, which is
smooth and homogeneous \cite{KY04}; so $X=\mathcal F$ is the subadjoint variety of $\mathfrak g$.
\item \emph{The chord norm} (Section~\ref{sec:OADP}). On the secant incidence of $X$, the chord function
$\chi(a\hat x+b\hat y)=\big(ab\,\omega(\hat y,\hat x)\big)^{2}$ is holomorphic and vanishes to order one along the tangent lines, because the
tangent spaces are Lagrangian (Lemmas~\ref{lem:chordlocal}, \ref{lem:chordetale}). Its norm along the chord map is a nonzero form of degree
$4\adp(X)$ divisible by the equation of $\tau(X)$ (Proposition~\ref{prop:chordnorm}), so $\codeg X\le4\adp(X)$.
\end{enumerate}
In the proof of Theorem~1, smoothness of $X$ is never used: the local computations take place at general points, the global inputs are closed conditions on $X$, and
smoothness comes at the end, from that of $\mathcal F$. The proof uses neither the classification of cubic forms nor Hwang's recognition
theorem, and no result on quaternionic-K\"ahler manifolds.

\emph{Organization.} Section~\ref{sec:charts} sets up Darboux charts, the cubic form and the osculating degeneration, and computes the
dimension of the dual variety. Section~\ref{sec:dualchart} computes the dual variety of $X_{F}$. Section~\ref{sec:curvproof} proves
Theorem~1 and its corollaries, and Section~\ref{sec:OADP} proves Theorem~2 and Corollary~\ref{cor:OADP}. Section~\ref{sec:QK} gives the
quaternionic-K\"ahler interpretation, proves Theorem~3, and draws the consequences for contact Fano manifolds.

\emph{Background.} The main ideas go back to the author's unpublished manuscripts of 1993 on Legendrian varieties and contact
Fano manifolds \cite{Ye93,Ye93c}. The first, cited in \cite[\S1]{LM07}, observes that the tangent directions of the minimal rational curves through a
general point of a contact Fano manifold form a Legendrian variety, and that for the exceptional adjoint varieties the varieties of lines through a
point of these Legendrian varieties are the Severi varieties; Landsberg and Manivel record these observations as communicated by the author
\cite[\S1.1]{LM01}. The second shows that the third fundamental form of a Legendrian variety is a cubic form whose partial derivatives span its
second fundamental form. The link with curvature comes from the author's recent work on the
singular LeBrun transform \cite{SPL}: read at a point of the twistor space, the quaternionic Weyl curvature of a Wolf space is a quartic form on the
contact hyperplane whose zero set is the dual variety of the VMRT (Proposition~\ref{prop:magicquartic}), and Theorem~1 answers the converse
question. The proofs of Theorems~1 and~2 are projective and use no result of \cite{SPL}; curvature enters only in Section~\ref{sec:QK}, where
Theorems~1 and~3 give a pointwise algebraic analogue of the LeBrun--Salamon conjecture (Remark~\ref{rem:LSpoint}).

\emph{How AI is used in this paper.} The problem and the direction of the research come from the author, and are based on his original
ideas in the unpublished manuscripts of 1993 \cite{Ye93,Ye93c} and in \cite{SPL}. Claude Opus~5.5 (Anthropic) supported the author interactively in
carrying out these ideas: in computations, in checking, and in drafting the initial version of the paper. The final version was also reviewed
independently by ChatGPT (\mbox{GPT-6}, \mbox{OpenAI}). The author takes full responsibility for the content, including any errors.

\section{Darboux charts and the osculating degeneration}
\label{sec:charts}

\subsection{The contact structure of \texorpdfstring{$\PP(V)$}{P(V)}}
\label{sec:flatmodel}

Throughout, $V=\CC^{2n+2}$ with a symplectic form $\omega$, and $X\subset\PP(V)=\PP^{2n+1}$ is a Legendrian variety with cone
$\hat X\subset V$. When $X^{*}\cong\tau(X)$ is a hypersurface
we write $Q_{X}$ for its reduced equation, of degree $\codeg X$.

The contact line bundle of $\PP(V)$ is $L=\OO(2)$; $\PP(V)$ is the adjoint variety of type $C$, embedded in $\PP(\mathfrak{sp}(V))$ by
$v_{2}$. A line $\ell=\PP(\hat\ell)$ is \emph{isotropic} if $\omega|_{\hat\ell}=0$; the isotropic lines are the integral curves of the
contact distribution. The lines through a point $p$ form $\PP(V/\hat p)\cong\PP^{2n}$, in which we take tangent cones at $p$; the isotropic
ones form the projectivized contact hyperplane
\[
\mathcal H_{p}=\PP(\hat p^{\omega}/\hat p)=\{\beta_{p}=0\},\qquad \beta_{p}=\omega(\hat p,\cdot).
\]
The tangent lines of $X$ through a smooth point $p$ form the Lagrangian subspace $\PP(T_{p}X)\subset\mathcal H_{p}$.

\subsection{Darboux charts and adapted frames}
\label{sec:darboux}

\emph{Linear coordinates.} Write $V=\CC e_{a}\oplus W\oplus W^{*}\oplus\CC e_{\beta}$, $W\cong\CC^{n}$, and $P=(a,z,\zeta,\beta)$, with
\[
\omega(P,P')=a\beta'-\beta a'+\langle z,\zeta'\rangle-\langle\zeta,z'\rangle .
\]
On the affine chart $\{a\ne0\}\cong\CC^{2n+1}$ we use the Darboux coordinates $(u;x;y)$, with $x=(x_{1},\dots,x_{n})$ and
$y=(y_{1},\dots,y_{n})$,
\[
x=\frac{z}{a},\qquad y=\frac{\zeta}{a},\qquad u=\frac12\Big(\frac{\beta}{a}+\langle x,y\rangle\Big),
\]
that is, $P\sim\big(1,\;x,\;y,\;2u-\langle x,y\rangle\big)$.
In them the contact form $\alpha|_{[P]}=\omega(P,\cdot)$ is, on $a=1$, $\alpha=\omega(P,dP)=2\,\theta_{0}$, with
$\theta_{0}=du-\sum_{i}y_{i}\,dx_{i}$ the standard Darboux form.

\emph{Legendrian graphs.} Where the projection of $X$ to the $x$-coordinates is \'etale, $X$ is the $1$-graph of a generating function:
\begin{equation}
\label{eq:darboux}
\begin{gathered}
X=\Big\{\,u=f(x),\quad y_{i}=\frac{\partial f}{\partial x_{i}}(x)\,\Big\},\\
\hat\jmath_{f}(x)=\big(1,\;x,\;\nabla f(x),\;2f(x)-\langle x,\nabla f(x)\rangle\big),
\end{gathered}
\end{equation}
the second expression being the same graph in the linear coordinates. Conversely $\theta_{0}$ vanishes on the $1$-graph of every
holomorphic $f$. We write $\jmath_{f}(x)=[\hat\jmath_{f}(x)]$.

\emph{Adapted frames.} A \emph{symplectic frame} is a basis $A_{0},\dots,A_{2n+1}$ of $V$ with $\omega(A_{0},A_{n+1})=1$,
$\omega(A_{i},A_{j+n+1})=\delta_{ij}$ for $1\le i,j\le n$, and $\omega=0$ on all other pairs; equivalently, a decomposition
$V=\CC e_{a}\oplus W\oplus W^{*}\oplus\CC e_{\beta}$ as above, with $A_{0}=e_{a}$, $A_{n+1}=e_{\beta}$, $(A_{i})_{1\le i\le n}$ a basis of
$W$ and $A_{k+n+1}$ the dual basis of $W^{*}$. It is \emph{adapted} to a smooth point $p\in X$ if $\hat p=\CC A_{0}$ and $\hat
T_{p}\hat X=\langle A_{0},\dots,A_{n}\rangle$. Adapted frames exist because $\hat T_{p}\hat X$ is Lagrangian; they are the frames of
Griffiths and Harris \cite[\S1]{GH79} adapted to $X$ to first order and to the symplectic structure. The pairs ($p$, adapted frame at $p$)
form a principal bundle $\mathcal F_{X}\to X^{\mathrm{sm}}$ over the smooth locus. Latin indices $i,j,k,l$ run over $1,\dots,n$ and Greek
indices $\mu$ over $n+2,\dots,2n+1$, except in the structure equations, where they run over $0,\dots,2n+1$.

\emph{Structure equations.} On the bundle of symplectic frames write $dA_{i}=\sum_{j}\omega_{ij}A_{j}$ and $d\omega_{ij}=\sum_{k}
\omega_{ik}\wedge\omega_{kj}$ \cite[\S1]{GH79}. Differentiating the constant values of $\omega(A_{i},A_{j})$ gives, for $0\le i,j\le n$,
\begin{equation}
\label{eq:spsym}
\omega_{i,j+n+1}=\omega_{j,i+n+1},\qquad \omega_{i+n+1,j+n+1}=-\omega_{ji}.
\end{equation}
On $\mathcal F_{X}$, $dA_{0}\in\hat T\hat X$, so $\omega_{0,n+1}=0$ and $\omega_{0\mu}=0$, and the forms $\omega_{i}:=\omega_{0i}$ give a
coframe of $T_{p}X\otimes\hat p^{*}$.

\begin{lemma}[The fundamental forms {\cite[\S3]{LM07}, \cite[\S2]{Hwa24}; see also \cite{Ye93c}}]
\label{lem:fundforms}
On $\mathcal F_{X}$, $\omega_{i,n+1}=0$ and $\omega_{i\mu}=\sum_{j}\sigma_{ij\mu}\,\omega_{j}$, with $\sigma_{ijk}:=\sigma_{ij,k+n+1}$
totally symmetric. Put $Q_{\mu}=\sum_{i,j}\sigma_{ij\mu}\,\omega_{i}\omega_{j}$ and $F_{p}=\frac16\sum_{i,j,k}\sigma_{ijk}\,\omega_{i}
\omega_{j}\omega_{k}$. Then:
\begin{enumerate}
\item The second fundamental form is $\mathrm{II}_{p}=\sum_{\mu}Q_{\mu}\otimes A_{\mu}$ modulo $\hat T_{p}\hat X$; it takes values in
$\hat p^{\omega}/\hat T_{p}\hat X\cong T_{p}^{*}X\otimes L_{p}$, and so identified it is the symmetric cubic $6F_{p}$.
\item $Q_{k+n+1}=2\,\partial F_{p}/\partial\omega_{k}$.
\item If $Q_{n+2},\dots,Q_{2n+1}$ are linearly independent, the second osculating space of $\hat X$ at $p$ is $\hat p^{\omega}$, and the
third fundamental form is $\mathrm{III}_{p}=-6F_{p}\otimes A_{n+1}$ modulo $\hat p^{\omega}$.
\end{enumerate}
\end{lemma}

\begin{proof}
By \eqref{eq:spsym}, $\omega_{i,n+1}=\omega_{0,i+n+1}=0$. The structure equation gives $0=d\omega_{0\mu}=\sum_{i}\omega_{i}\wedge\omega_{i\mu}$,
and Cartan's lemma gives $\omega_{i\mu}=\sum_{j}\sigma_{ij\mu}\omega_{j}$ with $\sigma_{ij\mu}=\sigma_{ji\mu}$; by \eqref{eq:spsym} again
$\sigma_{ijk}=\sigma_{kji}$, and the two symmetries generate $S_{3}$. (1): modulo $\hat T\hat X$, $d^{2}A_{0}\equiv\sum_{i}\omega_{i}\,dA_{i}
\equiv\sum_{\mu}Q_{\mu}A_{\mu}$, and $\omega(A_{l},A_{k+n+1})=\delta_{lk}$ pairs the $A_{\mu}$ with the tangent directions. (2) is Euler's
identity. (3): the values of $\mathrm{II}$ and $\hat T\hat X$ span $\hat p^{\omega}$. Differentiating once more, an $A_{n+1}$-component arises
only from $dA_{\mu}$, and as $\omega_{k+n+1,n+1}=-\omega_{k}$, $d^{3}A_{0}\equiv-\sum\sigma_{ijk}\omega_{i}\omega_{j}\omega_{k}\,A_{n+1}$
modulo $\hat p^{\omega}$.
\end{proof}

\emph{The Darboux chart as a moving frame.} Along the $1$-graph \eqref{eq:darboux} put $A_{0}=\hat\jmath_{f}(x)$,
$A_{i}=\partial_{i}\hat\jmath_{f}(x)$, $A_{n+1}=e_{\beta}$ and $A_{k+n+1}=(0,0,e^{k},-x_{k})$, with $e^{k}$ the dual basis of $W^{*}$. This
is a section of $\mathcal F_{X}$ over the chart, and
\begin{gather*}
dA_{0}=\sum_{i}dx_{i}\,A_{i},\qquad dA_{i}=\sum_{j,k}\frac{\partial^{3}f}{\partial x_{i}\partial x_{j}\partial x_{k}}\,dx_{j}\,A_{k+n+1},\\
dA_{k+n+1}=-dx_{k}\,A_{n+1},\qquad dA_{n+1}=0 .
\end{gather*}
So $\omega_{i}=dx_{i}$, and along this section
\begin{equation}
\label{eq:IIcubic}
\sigma_{ijk}=\frac{\partial^{3}f}{\partial x_{i}\,\partial x_{j}\,\partial x_{k}} .
\end{equation}

\subsection{The cubic chart and the osculating degeneration}
\label{sec:osc}

In the Darboux chart of a frame adapted to $p$, the point $p$ is the origin and $T_{p}X$ is the $x$-plane, so $f(0)=0$, $\nabla f(0)=0$ and
$\Hess f(0)=0$, and $f=F+F_{4}+F_{5}+\cdots$, with
\[
F(x)=F_{p}(x)=\frac16\sum_{i,j,k=1}^{n}\sigma_{ijk}(0)\,x_{i}x_{j}x_{k}\in S^{3}W^{*}
\]
the Taylor cubic of $f$ by \eqref{eq:IIcubic}: the \emph{cubic form} of $X$ at $p$, its second and third fundamental form. We write
$\Hess F\ne0$ when the Hessian determinant of $F$ is not identically zero.

\emph{The cubic chart.} By Euler's identity $2F-\langle x,\nabla F\rangle=-F$, so the $1$-graph of $F$ is the polynomial map
\[
\hat\jmath_{F}(x)=\big(1,\;x,\;\nabla F(x),\;-F(x)\big).
\]
Its closure $X_{F}$ is the \emph{osculating Legendrian variety} of $X$ at $p$ in the given frame. It is smooth on $\{a\ne0\}$, where it is
the $1$-graph itself, and contains $p_{\infty}=[e_{\beta}]=\lim_{\lambda\to\infty}\jmath_{F}(\lambda x)$. For instance $F=x^{3}$ ($n=1$) gives
the twisted cubic, $F=x_{1}x_{2}^{2}$ gives $\PP^{1}\times\PP^{1}$ embedded by $\OO(1,2)$, and for $F$ the norm of a semisimple cubic
Jordan algebra, with $\nabla F=x^{\#}$, $X_{F}$ is the subadjoint variety (\S\ref{sec:setting}).

\emph{The osculating degeneration.} The dilation $\delta_{t}(x,y,u)=(t^{-1}x,t^{-2}y,t^{-3}u)$ satisfies $\delta_{t}^{*}\theta_{0}=
t^{-3}\theta_{0}$, and maps the $1$-graph of $f$ to the $1$-graph of
\[
f_{t}(x)=t^{-3}f(tx)=F(x)+tF_{4}(x)+t^{2}F_{5}(x)+\cdots .
\]
These are the weights of $X$ near $p$: a point at distance $\varepsilon$ has $x\sim\varepsilon$, $y\sim\varepsilon^{2}$, $u\sim\varepsilon^{3}$.
As $\beta=2u-\langle x,y\rangle$ has weight three, $\delta_{t}$ is induced by the linear map $g_{t}=\mathrm{diag}(1,t^{-1},t^{-2},t^{-3})$ of
$V$, with $g_{t}^{*}\omega=t^{-3}\omega$. So each $g_{t}X$ is a Legendrian variety projectively equivalent to $X$, and as $t\to0$ the
generating functions converge to $F$. The flat limit of $g_{t}X$ contains $X_{F}$ as a component, and may have further components in
$\{a=0\}$; only the component $X_{F}$ is used.

\subsection{The dimension of the dual variety}
\label{sec:dualdefect}

For a Legendrian variety the dimension of the dual variety is read off the cubic form. Let $X$ be an irreducible Legendrian variety of
dimension $n\ge1$, possibly singular, that is not a linear space. Then $F_{p}\ne0$ at a general point $p$, since a variety whose second
fundamental form vanishes at a general point is linear \cite{GH79}. For $p\in X$ general (in particular smooth) and $v\in T_{p}X$ general,
let $c$ be the corank of the quadric $F_{p}(v,\cdot,\cdot)$, whose matrix in an adapted frame is a nonzero multiple of $\Hess F_{p}(v)$; so $c=0$ exactly when
$\Hess F_{p}\ne0$.

\begin{lemma}
\label{lem:dualdefect}
\leavevmode
\begin{enumerate}
\item $\dim X^{*}=\dim\tau(X)=2n-c$, and $\dim\Sec(X)\ge2n+1-c$. In particular $X^{*}$ is a hypersurface if and only if $\Hess F_{p}\ne0$
for $p\in X$ general, and then $X$ is linearly nondegenerate and secant non-defective.
\item If $X$ is smooth (and, as assumed throughout, not a linear space), then $c=0$: $X^{*}$ is a hypersurface, and $X$ is linearly nondegenerate
and secant non-defective.
\end{enumerate}
\end{lemma}

\begin{proof}
(1) This is the Legendrian case of \cite[(3.5), (5.5), (5.7)]{GH79}: by Lemma~\ref{lem:fundforms}(1) the quadrics of $|\mathrm{II}_{p}|$
are the $\sum_{i}\lambda_{i}\,\partial_{i}F_{p}$, and $\ker\mathrm{II}_{p}(v,\cdot)=\ker\Hess F_{p}(v)$. Directly: in the moving frame of the
Darboux chart near a general point, the map $(x,\lambda)\mapsto\sum_{i=0}^{n}\lambda_{i}A_{i}(x)$ is dominant
onto the cone $\hat\tau(X)$, and by the formulas for $dA_{0}$ and $dA_{i}$ its differential has image
\[
\hat T_{\jmath_{f}(x)}\hat X+\Big\{\sum_{i,j,k=1}^{n}\lambda_{i}\,\frac{\partial^{3}f}{\partial x_{i}\partial x_{j}\partial x_{k}}(x)\,v_{j}\,A_{k+n+1}:v\in W\Big\},
\]
of dimension $n+1+\mathrm{rank}\,\Hess F_{p'}(\lambda')$, where $p'=\jmath_{f}(x)$ and $\lambda'=(\lambda_{1},\dots,\lambda_{n})$, by
\eqref{eq:IIcubic}. In characteristic zero the generic rank of the differential is the dimension of the image, so $\dim\hat\tau(X)=2n+1-c$. If $X$ lies in a
hyperplane, which is of the form $\PP(v^{\omega})$, then $v\in(\hat T_{p}\hat X)^{\omega}=\hat T_{p}\hat X$ for every smooth point $p$, so $X$ is a cone
with vertex $[v]$; at a general point the direction $r\in T_{p}X$ of the ruling satisfies $F_{p}(r,\cdot,\cdot)=0$, as the embedded tangent space is
constant along the ruling, so $c\ge1$.

For the secant variety we use Terracini's lemma: by it and semicontinuity, $\dim(\hat T_{x}\hat X+\hat T_{y}\hat X)\le\dim\Sec(X)+1$ for all smooth
$x,y\in X$, with equality for general $x,y$. Take $p=\jmath_{f}(0)$ general, in the Darboux chart of a frame adapted at $p$, and $v\in W$ general, so
that $F(v)\ne0$, as $F=F_{p}\ne0$, and $\operatorname{rank}\Hess F(v)=n-c$. Put $\hat x(t)=\hat\jmath_{f}(tv)$, $y(t)=\jmath_{f}(tv)$ and $S(t)=\hat T_{p}\hat X+\hat T_{y(t)}\hat X$. The vectors $\hat x(t)$,
$\hat x'(t)=\sum_{i}v_{i}\,\partial_{i}\hat\jmath_{f}(tv)$ and $\partial_{i}\hat\jmath_{f}(tv)$ lie in $\hat T_{y(t)}\hat X$, and their values at $t=0$ in
$\hat T_{p}\hat X$, so for $t\ne0$ the vectors
\[
a_{i}(t)=t^{-1}\big(\partial_{i}\hat\jmath_{f}(tv)-\partial_{i}\hat\jmath_{f}(0)\big),\qquad
b(t)=t^{-3}\Big(\hat x(t)-\hat x(0)-\tfrac t2\big(\hat x'(t)+\hat x'(0)\big)\Big)
\]
lie in $S(t)$. They are holomorphic in $t$, with $a_{i}(0)=\big(0,0,\Hess F(v)e_{i},0\big)$, whose components in $W^{*}$ are the columns of
$\Hess F(v)$, and $b(0)=-\tfrac1{12}\hat x'''(0)$, whose $\beta$-component is $\tfrac12F(v)\ne0$, since the $\beta$-component of $\hat x(t)$ is
$2f(tv)-\langle tv,\nabla f(tv)\rangle=-t^{3}F(v)+O(t^{4})$. Choose $n-c$ indices $i$ for which the $\Hess F(v)e_{i}$ are linearly independent.
Together with a basis of $\hat T_{p}\hat X=\CC e_{a}\oplus W$, the corresponding $a_{i}(0)$ and $b(0)$ are linearly independent, as the first two
kinds span a direct sum of dimension $(n+1)+(n-c)$ in $\{\beta=0\}$. So a minor of these $2n+2-c$ vectors is nonzero at $t=0$, hence for small
$t\ne0$, and $\dim\Sec(X)+1\ge\dim S(t)\ge2n+2-c$, that is, $\dim\Sec(X)\ge2n+1-c$. If $c=0$, $X$ is therefore secant non-defective.

(2) Let $X$ be smooth and not a linear space, and suppose $c\ge1$. By~(1), $\dim\tau(X)=2n-c<2n$. By the theorem of Fulton and Hansen \cite{FH79},
\cite[Ch.~I, Thm.~1.4]{Zak93} (for smooth $X$ the tangent stars of \cite{Zak93} are the embedded tangent spaces), for smooth irreducible $X$ either
$\dim\tau(X)=2n$ and $\dim\Sec(X)=2n+1$, or $\tau(X)=\Sec(X)$; so $\tau(X)=\Sec(X)$, of dimension $2n-c$, contradicting~(1). Hence $c=0$, and~(1)
gives the rest. That $X^{*}$ is a hypersurface is \cite[Prop.~2.5(iii)]{Hwa24} and \cite[Prop.~17(2)]{LM07}, which is stated for Legendrian varieties without a smoothness hypothesis; by
Remark~\ref{rem:perazzo}, smoothness cannot be dropped. The exclusion of linear spaces is needed: for a Lagrangian subspace $\Lambda\subset V$, $\PP(\Lambda)\cong\PP^{n}$ is a smooth Legendrian
variety, it lies in $\PP(v^{\omega})$ for every $v\in\Lambda$, and its dual variety is $\PP(\Lambda^{\perp})\subset\PP(V^{*})$, with
$\Lambda^{\perp}$ the annihilator of $\Lambda$, which $\omega$ identifies with $\PP(\Lambda^{\omega})=\PP(\Lambda)$, again a $\PP^{n}$.
\end{proof}

\begin{remark}[The hypersurface hypothesis]
\label{rem:perazzo}
For singular $X$, the condition that $X^{*}$ be a hypersurface is not implied by linear nondegeneracy. Let $n=5$ and let
$F=x_{1}x_{4}^{2}+x_{2}x_{4}x_{5}+x_{3}x_{5}^{2}$ be Perazzo's cubic. Its partial derivatives are linearly independent, so $X_{F}\subset\PP^{11}$
is an irreducible, linearly nondegenerate Legendrian variety. But $\partial_{1}F\,\partial_{3}F=(\partial_{2}F)^{2}$, so $\det\Hess F\equiv0$,
with generic corank one. The translations of \S\ref{sec:dualchart} move every chart point of $X_{F}$ to the centre, where the cubic form is
$F$ by \eqref{eq:IIcubic}; so $\dim X_{F}^{*}=2n-1$ by Lemma~\ref{lem:dualdefect}(1), and $X_{F}$ is singular by
Lemma~\ref{lem:dualdefect}(2). Here $\dim\tau(X_{F})=9$ and $\dim\Sec(X_{F})=10$, so $X_{F}$ is secant defective, with $\delta(X_{F})=1$, and the dichotomy of Fulton and Hansen
\cite{FH79} behind Lemma~\ref{lem:dualdefect}(2) fails for singular $X$. In particular $X_{F}$ shows that the smoothness used in the proof of
\cite[Prop.~17(2)]{LM07}, through the theorem of Fulton and Hansen, is needed for its conclusion, although the statement there is made for
Legendrian varieties in general.
\end{remark}

\section{The dual variety of \texorpdfstring{$X_{F}$}{X\_F}}
\label{sec:dualchart}

Fix a cubic form $F$ on $W$ with $\Hess F\ne0$, and put
\[
\Theta=\nabla F(z)-a\zeta,\qquad C=2F(z)-a\langle\zeta,z\rangle-a^{2}\beta,
\]
polynomials on $V$ of degrees two and three. On the Darboux chart $a=1$ they are $\Theta=\nabla F(x)-y$ and $C=2\big(F(x)-u\big)$, the
defects of the $1$-graph of $F$, so that $X_{F}\cap\{a\ne0\}=\{\Theta=0,\ C=0\}$.

\begin{lemma}
\label{lem:tangency}
Let $P=(a,z,\zeta,\beta)$ with $a\ne0$, and $x\in W$. The hyperplane $\omega(P,\cdot)$ is tangent to $X_{F}$ at $\hat\jmath_{F}(x)$,
equivalently $P\in\hat T_{\jmath_{F}(x)}\hat X_{F}$, if and only if $s=x-z/a$ satisfies
\[
\nabla F(s)=\Theta/a^{2},\qquad F(s)=-C/(2a^{3}) .
\]
\end{lemma}

\begin{proof}
Put $h(x)=\omega(P,\hat\jmath_{F}(x))=-aF(x)-\beta+\langle z,\nabla F(x)\rangle-\langle\zeta,x\rangle$. Since $\nabla F$ is quadratic,
$\nabla F(x-z/a)=\nabla F(x)-a^{-1}\Hess F(x)z+a^{-2}\nabla F(z)$, so $\nabla h(x)=-a\big(\nabla F(s)-\Theta/a^{2}\big)$. Where $\nabla h=0$,
expanding $F(x)=F(s+z/a)$ and eliminating $\zeta$ gives $h(x)=2aF(s)+C/a^{2}$. The tangent space being Lagrangian, tangency at
$\hat\jmath_{F}(x)$ is $h=0$, $\nabla h=0$.
\end{proof}

The symplectic translations
\begin{multline*}
T_{w}(a,z,\zeta,\beta)=\big(a,\ z+aw,\ \zeta+\Hess F(w)z+a\nabla F(w),\\
\beta-\langle\zeta,w\rangle-\langle z,\nabla F(w)\rangle-aF(w)\big),\qquad w\in W,
\end{multline*}
satisfy $T_{w}\hat\jmath_{F}(x)=\hat\jmath_{F}(x+w)$ and fix $p_{\infty}$. So they preserve $X_{F}$ and $\tau(X_{F})$, and move every chart
point to $x=0$, where the cubic form of $X_{F}$ is $F$ by \eqref{eq:IIcubic}.

\begin{proposition}[The cylinder]
\label{prop:cylinder}
Let $\Hess F\ne0$. Then
\[
\tau(X_{F})\cap\{a\ne0\}=\CC^{n}_{x}\times\Gamma,\qquad \Gamma=\overline{\{(\nabla F(s),-2F(s)):s\in W\}}\subset W^{*}\times\CC,
\]
in the coordinates $(x,\theta,c)=\big(x,\ \nabla F(x)-y,\ 2F(x)-2u\big)$ of the Darboux chart, where $\Gamma$ is an irreducible hypersurface,
weighted homogeneous for the weights $(2,3)$ of $(\theta,c)$. Let $G(\theta,c)$ be its reduced equation, of weighted degree $e$.
\begin{enumerate}
\item The chart points of $X_{F}$ have $\theta=0$, $c=0$, and $\mult_{\jmath_{F}(x)}\tau(X_{F})=\mathrm{ord}_{0}G\ge2$.
\item $G(\Theta,C)$ is a homogeneous polynomial of degree $e$ on $V$, equal to $a^{2}$ times the reduced equation of $\tau(X_{F})$. Hence
$\codeg X_{F}=e-2$.
\item At the image of a general $s$, the normal to $\Gamma$ satisfies $\partial_{\theta}G=\partial_{c}G\cdot s$. $G$ is even in $c$.
\end{enumerate}
\end{proposition}

\begin{proof}
On the Darboux chart, $(x,y,u)\mapsto(x,\theta,c)$ is a triangular polynomial automorphism. Let $\Gamma^{\circ}=\{(\nabla F(s),-2F(s))\}$, so
that $\Gamma=\overline{\Gamma^{\circ}}$; the two may differ (for $F=x_{1}x_{2}^{2}$, $\Gamma=\{c^{2}=\theta_{1}\theta_{2}^{2}\}$ contains
$(0,1,0)\notin\Gamma^{\circ}$). Let $S\subset V$ be the union of the $\hat T_{r}\hat X_{F}$ over the chart points $r$. By
Lemma~\ref{lem:tangency}, $S\cap\{a=1\}$ is $\CC^{n}_{x}\times\Gamma^{\circ}$, the condition involving $P$ only through $(\theta,c)$. The chart
points are dense in the smooth locus of $X_{F}$, so $\hat\tau(X_{F})=\overline{S}$, and as each $\hat T_{r}\hat X_{F}$ contains $r$, which
has $a=1$, $\tau(X_{F})\cap\{a\ne0\}$ is the closure of $S\cap\{a=1\}$, that is, $\CC^{n}_{x}\times\Gamma$. The set $\Gamma$ is irreducible,
of dimension $n$ because $\nabla F$ is generically finite. (3): the tangent vectors of $\Gamma$ at the image of $s$ are
$(\Hess F(s)v,-2\langle\nabla F(s),v\rangle)$, and $\langle s,\Hess F(s)v\rangle=2\langle\nabla F(s),v\rangle$. The symmetry $s\mapsto-s$ fixes
$\nabla F(s)$ and changes the sign of $F(s)$, so $G(\theta,-c)=\pm G(\theta,c)$, and the minus sign would make $c$ divide the irreducible
$G$, that is, $G=c$, which is impossible as $F\not\equiv0$. (1): a weighted homogeneous $G$ with a linear monomial is $\lambda(\theta)$ or
$c$; the first would put $\nabla F(W)$ in a hyperplane, contradicting $\Hess F\ne0$. (2): $G(\Theta/a^{2},C/a^{3})=a^{-e}G(\Theta,C)$, and
its restriction to $a=1$ is irreducible. Expanding at $a=0$: the $a^{0}$-term is $G(\nabla F(z),2F(z))=0$, the image of $s=-z$; the
$a^{1}$-term vanishes by (3); and the $a^{2}$-term is $-\beta\,\partial_{c}G(\nabla F(z),2F(z))$ plus terms free of $\beta$. Here
$\partial_{c}G\not\equiv0$, since $G$ involves $c$ ($G=G(\theta)$ would put the dominant $\nabla F(W)$ in a hypersurface), and
$\partial_{c}G$ does not vanish on the irreducible $\Gamma$, having lower degree in $c$ than $G$. So exactly $a^{2}$ divides.
\end{proof}

\begin{proposition}[Semicontinuity]
\label{prop:semicont}
Let $X$ be an irreducible Legendrian variety whose dual variety is a hypersurface, let $p\in X$ be a smooth point at which $F=F_{p}$ has $\Hess F\ne0$, fix
an adapted frame at $p$, and put $d=\codeg X$. Give $(a,z,\zeta,\beta)$ the weights $0,1,2,3$, those of $\delta_{t}$ on $(x,y,u)$, write
$Q_{X}(g_{t}^{-1}P)=\sum_{w\ge w_{0}}t^{w}Q_{(w)}(P)$ with $Q_{(w)}$ the part of weight $w$, and put $Q_{0}=Q_{(w_{0})}\ne0$.
\begin{enumerate}
\item In the projective space of hypersurfaces of degree $d$, $\tau(g_{t}X)\to\{Q_{0}=0\}$ as $t\to0$.
\item $\tau(X_{F})\subset\{Q_{0}=0\}$, so $Q_{X_{F}}$ divides $Q_{0}$ and $\codeg X_{F}\le\codeg X$.
\item $\codeg X_{F}=\codeg X$ if and only if $Q_{0}$ is a nonzero multiple of $Q_{X_{F}}$.
\end{enumerate}
\end{proposition}

\begin{proof}
(1) Since $g_{t}$ is linear, $\tau(g_{t}X)=g_{t}\tau(X)$, with equation $Q_{X}\circ g_{t}^{-1}$. Each $Q_{(w)}$ is homogeneous of degree $d$, so
$H(P,t)=t^{-w_{0}}Q_{X}(g_{t}^{-1}P)$ is a polynomial in $(P,t)$ with $H(\cdot,0)=Q_{0}$.

(2) Near $p$, $X$ is the $1$-graph of a holomorphic $f=F+R$ on a ball, with $R=O(|x|^{4})$. By the Cauchy estimates, $|D^{k}R(x)|\le
C|x|^{4-k}$ on a smaller ball $B'$, for $k\le2$. For $f_{t}(x)=t^{-3}f(tx)$ and $x$ in a compact set $K$ with $tK\subset B'$,
\[
\big|D^{k}(f_{t}-F)(x)\big|=t^{k-3}\big|(D^{k}R)(tx)\big|\le C\,t\,|x|^{4-k}\qquad(k=0,1,2),
\]
so $f_{t}\to F$ on $K$ with its first and second derivatives. Since $g_{t}\hat\jmath_{f}(tx)=\hat\jmath_{f_{t}}(x)$, the point
$r_{t}=\jmath_{f_{t}}(x)$ is a smooth point of $g_{t}X$, and $\hat T_{r_{t}}(g_{t}X)$ is spanned by $\hat\jmath_{f_{t}}(x)$ and the
$\partial_{i}\hat\jmath_{f_{t}}(x)$. These converge to vectors spanning $\hat T_{r}X_{F}$, $r=\jmath_{F}(x)$, which are independent. So every
$P\in\hat T_{r}X_{F}$ is a limit of points $P_{t}\in\hat\tau(g_{t}X)$, and $Q_{0}(P)=\lim H(P_{t},t)=0$. By the proof of
Proposition~\ref{prop:cylinder}, $\tau(X_{F})\subset\{Q_{0}=0\}$, and as $\tau(X_{F})$ is an irreducible hypersurface, $Q_{X_{F}}$ divides
$Q_{0}$.

(3) Write $Q_{0}=Q_{X_{F}}\cdot R_{0}$; then $\deg R_{0}=\codeg X-\codeg X_{F}$.
\end{proof}

The divisibility $Q_{X_{F}}\mid Q_{0}$ in (2) can be proper. For the Legendrian curve with generating function $f=x^{3}+x^{4}$, whose osculating variety is the
twisted cubic, $\codeg X=6$ and $Q_{0}=a^{2}\,Q_{X_{F}}$.

\emph{The tangent cone formula.} Write the reduced equation of $\Gamma$ as
\[
G(\theta,c)=\sum_{k=0}^{m}g_{k}(\theta)\,c^{k},\qquad m=\deg_{c}G,\qquad \LC=g_{m},
\]
with $g_{k}$ homogeneous of degree $(e-3k)/2$, so that $e=3m+2\deg\LC$. On the space of lines through $p=[e_{a}]$, $\PP(V/\hat p)$, the
coordinates are $(z,\zeta,\beta)$, and $\mathcal H_{p}=\{\beta=0\}$.

\begin{proposition}[The tangent cone formula]
\label{prop:leaf}
Let $p$ be a chart point of $X_{F}$.
\begin{enumerate}
\item In $\PP(V/\hat p)$, the tangent cone of $\tau(X_{F})$ at $p$ is $\mathrm{TC}_{p}\tau(X_{F})=m\cdot\mathcal H_{p}+\{\LC(-\zeta)=0\}$, the
second term being a cone with vertex $\{\zeta=0\}\supset\PP(T_{p}X_{F})$ over a divisor of degree $\deg\LC$ in $\PP(W^{*})$.
\item $\mult_{p}\tau(X_{F})=m+\deg\LC$, and $\codeg X_{F}=3m+2\deg\LC-2$.
\item $m\ge2$ and $m$ is even. Hence $\codeg X_{F}\ge4$, with equality if and only if $\mathrm{TC}_{p}\tau(X_{F})=2\,\mathcal H_{p}$, if and
only if $G=g_{2}c^{2}+g_{0}(\theta)$ with $g_{2}$ a nonzero constant and $g_{0}$ a cubic form.
\end{enumerate}
\end{proposition}

\begin{proof}
By the translations we may take $p=\jmath_{F}(0)$. At $a=1$, $\Theta$ and $C$ have linear parts $-\zeta$ and $-\beta$. A monomial
$\theta^{\gamma}c^{k}$ of $G$ has $2|\gamma|+3k=e$, so its contribution to $G(\Theta,C)$ starts in order $|\gamma|+k=(e-k)/2$, smallest
exactly for $k=m$. Hence the lowest-order part of $G(\Theta,C)$ at $p$ is $\LC(-\zeta)(-\beta)^{m}$, which gives (1) and
$\mult=(e-m)/2=m+\deg\LC$; with $\codeg X_{F}=e-2$ this gives (2). For (3): the projection $\Gamma\to W^{*}$ is dominant and generically finite,
and $\Gamma\smallsetminus\Gamma^{\circ}$ has dimension less than $n$, so for general $\theta$ the fibre of $\Gamma$ over $\theta$ is that of
$\Gamma^{\circ}$. So for general $\theta$, $G(\theta,\cdot)$ is squarefree of degree $m$ ($G$ is irreducible, so its discriminant in $c$ is
not identically zero, and $\LC(\theta)\ne0$), with roots the values $-2F(t)$, $t\in\nabla F^{-1}(\theta)$. These include the two distinct
values $\mp2F(s)$ when $\theta=\nabla F(s)$, $F(s)\ne0$, so $m\ge2$, and $m$ is even because $G$ is even in $c$. So $\codeg X_{F}=4$ if and
only if $m=2$ and $\LC$ is constant; then $g_{1}$ would have degree $3/2$, so $g_{1}=0$ and $g_{0}$ is a cubic form. An $\LC$-cone is never
a multiple of $\{\beta=0\}$, so this is the case $\mathrm{TC}_{p}=2\,\mathcal H_{p}$.
\end{proof}

For example, $F=x_{1}x_{2}x_{3}$ has $(m,\LC,\mult,\codeg)=(2,1,2,4)$; $F=x_{1}(x_{1}x_{3}+x_{2}^{2})$ has
$G=\theta_{2}^{4}+8\theta_{1}\theta_{2}^{2}\theta_{3}+16\theta_{1}^{2}\theta_{3}^{2}-16\theta_{3}c^{2}$, hence $(2,\theta_{3},3,6)$;
$F=x_{1}^{3}+x_{1}x_{2}x_{3}+x_{2}^{2}x_{4}$ has $(2,\theta_{4}^{3},5,10)$; and $F=x_{1}^{3}+x_{2}^{3}$ has $(4,1,4,10)$. (We checked these
by computer algebra.)

\emph{Codegree four and cubic forms.} The \emph{multiplicative Legendre transform} \cite[\S3.3]{EKP} of $F$ is the function $f_{*}$ on
$W^{*}$, homogeneous of degree three and possibly multivalued, defined by $f_{*}\big(\nabla F(x)/F(x)\big)=1/F(x)$; as $f_{*}$ is homogeneous of degree three, a cubic form $h$ on $W^{*}$ is $f_{*}$ exactly when
$h(\nabla F)=F^{2}$.

\begin{corollary}
\label{cor:mlt}
Let $\Hess F\ne0$. Then $\codeg X_{F}=4$ if and only if the multiplicative Legendre transform $f_{*}$ of $F$ is a cubic form, and then
$G=c^{2}-4f_{*}(\theta)$ up to a scalar.
\end{corollary}

\begin{proof}
If $\codeg X_{F}=4$, then $G=g_{2}c^{2}+g_{0}(\theta)$ by Proposition~\ref{prop:leaf}(3), and on $\Gamma^{\circ}$, $4g_{2}F(s)^{2}+
g_{0}(\nabla F(s))=0$; so $h=-g_{0}/4g_{2}$ satisfies $h(\nabla F)=F^{2}$. Conversely, if $h(\nabla F)=F^{2}$ for a cubic form $h$, then
$c^{2}-4h(\theta)$ vanishes on $\Gamma^{\circ}$, hence on $\Gamma$. It is irreducible, since $4h$, of odd degree, is not a square; so it is the
reduced equation of $\Gamma$, of weighted degree $e=6$, and $\codeg X_{F}=e-2=4$ by Proposition~\ref{prop:cylinder}(2).
\end{proof}

\begin{proposition}[Subadjoint varieties have codegree four]
\label{prop:jordan}
Let $F$ be the norm of a semisimple cubic Jordan algebra. Then $\codeg X_{F}=4$. Hence every subadjoint variety is a smooth, irreducible,
linearly nondegenerate Legendrian variety whose dual variety is a quartic hypersurface.
\end{proposition}

\begin{proof}
Identify $W^{*}$ with $W=J$ by the trace form $\mathrm{Tr}$, so that $\nabla F(x)=x^{\#}$. The adjoint identity $(x^{\#})^{\#}=F(x)\,x$
\cite{McC69} and Euler's identity $\mathrm{Tr}(y^{\#},y)=3F(y)$, applied to $y=x^{\#}$, give $3F(x^{\#})=\mathrm{Tr}(F(x)x,x^{\#})=3F(x)^{2}$; for
$J=\mathrm{Sym}_{3}(\CC)$ and $M_{3}(\CC)$ this is $\det(\mathrm{adj}\,A)=(\det A)^{2}$. So $h=F$, transported to $W^{*}$, satisfies
$h(\nabla F)=F^{2}$, and $f_{*}$ is a cubic form (see also \cite[\S3.4]{EKP}). The adjoint identity also shows that the polar map $[x]\mapsto[x^{\#}]$ is
birational, being its own inverse; so $\nabla F$ is dominant and $\Hess F\ne0$, and Corollary~\ref{cor:mlt} gives $\codeg X_{F}=4$. A subadjoint variety is such an $X_{F}$ (\S\ref{sec:setting}); it is
homogeneous, hence smooth, it is irreducible, it is linearly nondegenerate because the partial derivatives of $F$ are linearly independent,
and its dual variety is a hypersurface by Lemma~\ref{lem:dualdefect}(1), the cubic form at every chart point being $F$.
\end{proof}

\section{Proof of Theorem 1}
\label{sec:curvproof}

Throughout this section $X\subset\PP^{2n+1}$, $n\ge1$, is an irreducible Legendrian variety, possibly singular, whose
dual variety is a hypersurface of degree four, hence linearly nondegenerate (Lemma~\ref{lem:dualdefect}(1)); by Lemma~\ref{lem:dualdefect}(2) this covers case~(a) of Theorem~1. By Lemma~\ref{lem:dualdefect}(1),
$\Hess F_{p}\ne0$ for $p\in X$ general.

\emph{Notation.} $Q=Q_{X}$ is the equation of $X^{*}\cong\tau(X)$; $Q(u,v,w,y)$ is its full polarization, with $Q(u)=Q(u,u,u,u)$; $T$ is the
symmetric trilinear map with $\omega(T(u,v,w),y)=Q(u,v,w,y)$; and $\varphi(u)=T(u,u,u)$, so that $dQ_{u}=4\,\omega(\varphi(u),\cdot)$ and
$\omega(\varphi(u),u)=Q(u)$. For $p\in X$ put $\beta_{p}=\omega(\hat p,\cdot)$. By reflexivity the tangent hyperplane of $\tau(X)$ along the
ruling $\PP(\hat T_{p}\hat X)$ is $\hat p^{\omega}$; this condition being closed, $dQ=\lambda_{p}\,\beta_{p}$ on all of $\hat T_{p}\hat X$, for
every smooth point $p\in X$, with $\lambda_{p}$ a cubic form on $\hat T_{p}\hat X$.

\begin{lemma}[The tangent cone of $\tau(X)$]
\label{lem:TCX}
For $p\in X$ general,
\[
6\,Q(\hat p,\hat p,v,w)=\kappa(p)\,\beta_{p}(v)\beta_{p}(w)\quad\text{for all }v,w\in V,\qquad \kappa(p)\neq0.
\]
Equivalently, the tangent cone of $\tau(X)$ at $p$ is $2\,\mathcal H_{p}$.
\end{lemma}

\begin{proof}
Use an adapted frame at $p$ and the weights $0,1,2,3$ of Proposition~\ref{prop:semicont}, so that $\tau(X_{F})\subset\{Q_{0}=0\}$. By
Propositions~\ref{prop:cylinder} and~\ref{prop:leaf}(3), $\tau(X_{F})$ is an irreducible hypersurface of degree $e-2\ge4=\deg Q_{0}$. Hence
$Q_{0}$ is a nonzero multiple of $G(\Theta,C)/a^{2}$ and $e=6$. Since $\Theta$ and $C$ have weights two and three, $Q_{0}$ has weight six, so
every monomial of $Q$ has weight at least six. The coefficients of $a^{4}$ and $a^{3}$ have weight at most three and vanish. The coefficient
of $a^{2}$ is a quadratic form in $(z,\zeta,\beta)$, and among the quadratic monomials ($zz$: 2, $z\zeta$: 3, $z\beta$: 4, $\zeta\zeta$: 4,
$\zeta\beta$: 5, $\beta\beta$: 6) only $\beta^{2}$ has weight at least six; so it is $\kappa\beta^{2}$, and $Q(e_{a}+\varepsilon v)=
\kappa\,\beta(v)^{2}\varepsilon^{2}+O(\varepsilon^{3})$. Finally $\kappa\ne0$: $e=6=3m+2\deg\LC$ with $m\ge2$ gives $m=2$ and $\LC=g_{2}$
constant, and $g_{2}C^{2}$ contributes $g_{2}a^{4}\beta^{2}$ to $G(\Theta,C)$, while $g_{0}(\Theta)$ contains no $\beta$.
\end{proof}

So codegree four, through the osculating degeneration, makes $\tau(X)$ itself have tangent cone $2\,\mathcal H_{p}$ at a general point of $X$:
from a point of $X$ the quartic looks like the square of the contact form there. At $v=\hat p$ the lemma gives $Q(\hat p,\hat p,\hat p,\cdot)=0$
for $p$ general, hence, the condition being closed, for every $p\in X$: $\tau(X)$ is singular along $X$.

\begin{lemma}[The rulings]
\label{lem:rulingX}
Assume that $Q(\hat x,\hat x,\hat x,\cdot)=0$ for all $x\in X$, and let $p\in X$ be a smooth point. Consider:
\begin{enumerate}
\item $Q(\hat p,\hat p,\cdot,\cdot)$ is a multiple of $\beta_{p}^{2}$;
\item $Q(\hat p,\hat T_{p}\hat X,\hat T_{p}\hat X,V)=0$;
\item $\lambda_{p}$ is constant along $\hat p$ on $\hat T_{p}\hat X$.
\end{enumerate}
Then (1)$\Rightarrow$(2)$\Leftrightarrow$(3), and (2)$\Rightarrow$(1) if $F_{p}$ is not a cone, for instance if $\Hess F_{p}\ne0$.
\end{lemma}

\begin{proof}
We work on $\mathcal F_{X}$ with the structure equations of \S\ref{sec:darboux}; fix $Y\in V$. Since $Q(A_{0},A_{0},A_{0},Y)$ vanishes on
$\mathcal F_{X}$, differentiating with $dA_{0}=\omega_{00}A_{0}+\sum_{i}\omega_{i}A_{i}$ gives $Q(A_{0},A_{0},A_{i},Y)=0$. Differentiating this
with $dA_{i}\equiv\sum_{j,k}\sigma_{ijk}\omega_{j}A_{k+n+1}$ modulo $\hat T\hat X$ (Lemma~\ref{lem:fundforms}) and taking the coefficient of
$\omega_{j}$ gives
\[
2\,Q(A_{0},A_{i},A_{j},Y)+\sum_{k}\sigma_{ijk}\,Q(A_{0},A_{0},A_{k+n+1},Y)=0 .
\]
So (2) is equivalent to $\sum_{k}\sigma_{ijk}Q(A_{0},A_{0},A_{k+n+1},V)=0$ for all $i,j$. The $A_{\mu}$ lie in $\hat p^{\omega}$, which gives
(1)$\Rightarrow$(2). The vectors $\sum_{k}\sigma_{ijk}A_{k+n+1}$ span $\langle A_{n+2},\dots,A_{2n+1}\rangle$ exactly when the quadrics
$Q_{k+n+1}=2\,\partial F_{p}/\partial\omega_{k}$ are linearly independent, that is, when $F_{p}$ is not a cone; then (2) gives
$Q(A_{0},A_{0},\cdot,\cdot)=0$ on $\hat p^{\omega}\times V$, and a symmetric form vanishing on $\hat p^{\omega}\times V$ is a multiple of
$\beta_{p}^{2}$. For (2)$\Leftrightarrow$(3), expand $\lambda_{p}(s\hat p+v)\,\beta_{p}(w)=4Q(s\hat p+v,s\hat p+v,s\hat p+v,w)$ in $s$: the
coefficients of $s$ and $s^{2}$ are $12Q(\hat p,v,v,w)$ and $12Q(\hat p,\hat p,v,w)$.
\end{proof}

\begin{proposition}[The first identity]
\label{prop:I1}
The function $\kappa$ is constant on $X$, and
\[
T\big(u,u,\varphi(u)\big)=\tfrac{\kappa}{12}\,Q(u)\,u\qquad\text{for all }u\in V.
\]
\end{proposition}

\begin{proof}
The condition $Q(\hat p,\hat p,v,w)\,\beta_{p}(v')\beta_{p}(w')=Q(\hat p,\hat p,v',w')\,\beta_{p}(v)\beta_{p}(w)$ for all $v,w,v',w'\in V$ is
closed in $\hat p$; it holds at general points of $X$ by Lemma~\ref{lem:TCX}, hence at every point, singular or not. The ratio
\[
\kappa(p)=\frac{6\,Q(\hat p,\hat p,v_{0},v_{0})}{\omega(\hat p,v_{0})^{2}},
\]
independent of $v_{0}$ with $\omega(\hat p,v_{0})\ne0$, is therefore a regular function on the irreducible projective variety $X$, hence a
nonzero constant. By Lemma~\ref{lem:rulingX}, (2) holds at every smooth point $p\in X$. Let $P\in\hat T_{p}\hat X$ be a general point of
$\hat\tau(X)$. Then $\varphi(P)=\tfrac14\lambda_{p}(P)\hat p$, and $D^{2}Q_{P}(\hat p,\cdot)=\partial_{\hat p}\lambda_{p}(P)\,\beta_{p}$
vanishes; so $T(P,P,\hat p)=0$ and $T(P,P,\varphi(P))=0$. Thus the quintic map $u\mapsto T(u,u,\varphi(u))$ vanishes on $\hat\tau(X)$, whose equation $Q$
is reduced and irreducible, and $T(u,u,\varphi(u))=Q(u)\,Mu$ with $M$ linear. To find $M$, expand at $u=\hat p+\varepsilon w$, with
$\beta=\beta_{p}(w)$. By Lemma~\ref{lem:TCX}, $T(\hat p,\hat p,w)=\tfrac\kappa6\beta\hat p$ and $T(\hat p,\hat p,\hat p)=0$, so
\[
\varphi(u)=\varepsilon\varphi_{1}+\varepsilon^{2}\varphi_{2}+O(\varepsilon^{3}),\qquad \varphi_{1}=3T(\hat p,\hat p,w)=\tfrac\kappa2\beta\hat p,
\]
and $\varphi_{2}=3T(\hat p,w,w)$,
with $\beta_{p}(\varphi_{2})=-3Q(\hat p,\hat p,w,w)=-\tfrac\kappa2\beta^{2}$. The coefficient of $\varepsilon^{2}$ in $T(u,u,\varphi(u))$ is
\[
2T(\hat p,w,\varphi_{1})+T(\hat p,\hat p,\varphi_{2})=\tfrac{\kappa^{2}}{6}\beta^{2}\hat p-\tfrac{\kappa^{2}}{12}\beta^{2}\hat p=\tfrac{\kappa^{2}}{12}\beta^{2}\hat p ,
\]
and $Q(u)=\kappa\beta^{2}\varepsilon^{2}+O(\varepsilon^{3})$. So $M\hat p=\tfrac\kappa{12}\hat p$ for all $p\in X$, and $M=\tfrac\kappa{12}$ because
$X$ spans $V$.
\end{proof}

A \emph{Freudenthal triple system} is a symplectic vector space $(V,\omega)$ with a symmetric trilinear map $T'\colon S^{3}V\to V$ such that
$\omega(T'(x,y,z),w)$ is totally symmetric and
\[
T'\big(\varphi'(x),x,y\big)=\omega(y,x)\,\varphi'(x)+\omega\big(y,\varphi'(x)\big)\,x,\qquad \varphi'(x)=T'(x,x,x),
\]
for all $x,y\in V$ \cite{Fre54,Mey68,Fer72}; its quartic norm is $\omega(\varphi'(x),x)$. We use Elduque's formulation \cite[\S4]{Eld07}. Write
$(x|y)=\omega(x,y)$ and $xyz=T'(x,y,z)$. Elduque's axioms for a Freudenthal triple system are: $xyz$ is symmetric \cite[(4.6a)]{Eld07};
$(x|yzt)$ is symmetric \cite[(4.6b)]{Eld07}; and, \cite[(4.6c)]{Eld07},
\[
(xyy)xz+(yxx)yz+(xyy|z)x+(yxx|z)y+(x|z)\,xyy+(y|z)\,yxx=0 .
\]
The specialization $y=x$ of (4.6c) is twice the identity displayed above, and the part of bidegree $(2,2)$ in $(x,y)$ of that identity at $x+y$ is
three times (4.6c); so the two forms of the axiom are equivalent. A \emph{symplectic triple system} \cite[(4.1a)--(4.1d)]{Eld07} is a vector space
with an alternating form $(\,|\,)$ and a triple product $[xyz]$ such that $[xyz]=[yxz]$, $[xyz]-[xzy]=(x|z)y-(x|y)z+2(y|z)x$,
$[xy[uvw]]=[[xyu]vw]+[u[xyv]w]+[uv[xyw]]$ and $([xyu]|v)+(u|[xyv])=0$. By \cite[Thm.~4.7]{Eld07}, $(V,xyz,(\,|\,))$ is a Freudenthal triple system
if and only if $(V,[xyz],(\,|\,))$ is a symplectic triple system, where $[xyz]=xyz+(x|z)y+(y|z)x$.

\begin{proposition}[Freudenthal's identity]
\label{prop:F4}
For all $u,v\in V$,
\[
T\big(\varphi(u),u,v\big)=\tfrac{\kappa}{12}\big[\omega(\varphi(u),v)\,u+\omega(u,v)\,\varphi(u)\big],\qquad \varphi(\varphi(u))=-\tfrac{\kappa^{2}}{16}\,Q(u)^{2}\,u .
\]
Hence $(V,\omega,T')$, with $T'=-\tfrac{12}{\kappa}T$, is a Freudenthal triple system.
\end{proposition}

\begin{proof}
Since $\kappa$ is constant, $Q(A_{0},A_{0},v,w)=\tfrac{\kappa}6\,\omega(A_{0},v)\,\omega(A_{0},w)$ holds on $\mathcal F_{X}$ for fixed $v,w\in V$.
Differentiating it with $dA_{0}=\omega_{00}A_{0}+\sum_{i}\omega_{i}A_{i}$, the coefficient of $\omega_{i}$ gives
$Q(A_{0},A_{i},v,w)=\tfrac{\kappa}{12}[\omega(A_{0},v)\omega(A_{i},w)+\omega(A_{0},w)\omega(A_{i},v)]$; so for $v'\in\hat T_{p}\hat X$,
$T(\hat p,v',v)=\tfrac{\kappa}{12}[\beta_{p}(v)v'+\omega(v',v)\hat p]$. For $u\in\hat\tau(X)$ on $\hat T_{p}\hat X$, $\varphi(u)\in\CC\hat p$,
and this is the first identity at $u$. The difference of the two sides is a polynomial in $u$, linear in $v$, vanishing for $u\in\hat\tau(X)$;
so it equals $Q(u)S(v)$ with $S$ linear, and at $v=u$ it vanishes by Proposition~\ref{prop:I1}, since $\omega(\varphi(u),u)=Q(u)$. So $S=0$.
For the second identity, put $c=\kappa/12$ and differentiate Proposition~\ref{prop:I1} in the direction $h$:
$2T(u,h,\varphi)+3T(u,u,T(u,u,h))=4c\,\omega(\varphi,h)u+cQh$. At $h=\varphi$ this gives $T(u,\varphi,\varphi)=-cQ\varphi$; differentiating
this once more and setting $h=\varphi$ gives $T(\varphi,\varphi,\varphi)=-9c^{2}Q^{2}u$. The normalization $T'=-\frac{12}{\kappa}T$ turns the
first identity into Freudenthal's axiom. Replacing $Q$ by $cQ$ multiplies both $T$ and $\kappa$ by $c$, so $T'$ does not depend on the choice
of the equation $Q$.
\end{proof}

In the Lie algebra of a contact grading these identities are known: in terms of the symplectic triple product
$[xyz]=T'(x,y,z)+\omega(x,z)y+\omega(y,z)x$ of Theorem~\ref{thm:curv} below and $q=12Q/\kappa$, they read $[aa[aaa]]=3q(a)a$ and
$[[aaa][aaa][aaa]]=-9q(a)^{2}a$, the form in which they appear in \cite[Prop.~4]{KY04}. There they follow from the Lie algebra; here they are derived
from codegree four, and the Lie algebra is built from them.

\emph{The variety of Kaji and Yasukura.} Let $\mathfrak g$ be a simple Lie algebra with a grading $\mathfrak g=\bigoplus_{j=-2}^{2}\mathfrak
g_{j}$ such that $\dim\mathfrak g_{\pm2}=1$ and $\mathfrak g_{1}\ne0$, a \emph{graded Lie algebra of contact type} in the sense of
\cite[\S0]{KY04}. The bracket $\mathfrak g_{1}\times\mathfrak g_{1}\to\mathfrak g_{2}$ is a symplectic form on $\mathfrak g_{1}$. Let
$\mathcal F\subset\PP(\mathfrak g_{1})$ be the projectivization of $\{x\in\mathfrak g_{1}\smallsetminus0:(\operatorname{ad}x)^{2}\mathfrak
g_{-2}=0\}$, with its reduced structure, and let $G_{00}$ be the connected subgroup of the adjoint group with Lie algebra
$\mathfrak g_{00}=\{D\in\mathfrak g_{0}:[D,\mathfrak g_{\pm2}]=0\}$.

\begin{theorem}[Kaji and Yasukura {\cite[Thm.~B(1), Cor.~B1(1), Cor.~B2]{KY04}}]
\label{thm:KY}
Suppose $\mathcal F\ne\emptyset$, and let $\dim\mathfrak g_{1}=2n+2$.
\begin{enumerate}
\item $G_{00}$ acts transitively on each irreducible component of $\mathcal F$, and $\mathcal F$ is smooth and equidimensional of dimension
$n$.
\item If $\mathcal F$ is reducible, then $\mathfrak g_{1}=\mathfrak s_{1}\oplus\mathfrak s_{2}$ with $\mathfrak s_{1},\mathfrak s_{2}$
irreducible $\mathfrak g_{00}$-modules of dimension $n+1$, and $\mathcal F=\PP(\mathfrak s_{1})\sqcup\PP(\mathfrak s_{2})$.
\end{enumerate}
\end{theorem}

Kaji and Yasukura prove these statements uniformly, without the classification of simple Lie algebras \cite[\S0]{KY04}; their dimension
convention is $\dim\mathfrak g_{1}=2n$. Every simple Lie algebra of rank at least two has such a grading, the contact grading
\cite[\S1]{KY04}. In their notation $\mathcal F=V_{1}\subset V_{2}\subset V_{3}\subset\PP(\mathfrak g_{1})$, where
$V_{k}=\PP\{x:(\operatorname{ad}x)^{k+1}\mathfrak g_{-2}=0\}$; in the situation of Theorem~\ref{thm:curv} below, $V_{1}=X$, $V_{3}$ is the
quartic hypersurface $\{Q=0\}=\tau(X)\cong X^{*}$, and $V_{2}$, cut out by the cubics $\varphi=0$, is its singular locus, since
$dQ_{u}=4\,\omega(\varphi(u),\cdot)$. The same variety appears, with $\mathfrak g_{1}$ and $\mathfrak g_{-1}$ exchanged, as
$X_{\mathfrak g}=\{[y]:[y,[y,x_{\theta}]]=0\}$ in Mukai's work, where it is identified with the cubic Veronese variety of a Jordan algebra
\cite[(5.1), \S5]{Muk98}; the work of Kaji and Yasukura began as a search for proofs of statements announced by Mukai \cite[\S0]{KY04}.

\begin{theorem}[The Lie algebra]
\label{thm:curv}
Let $X$ be as above, of codegree four, and $T'=-\tfrac{12}{\kappa}T$. Let $\mathrm{inder}=\mathrm{span}\{d_{x,y}\}\subset\mathfrak{sp}(V)$ be
the Lie algebra of inner derivations of the triple system. Then the Lie algebra $\mathfrak g=\mathfrak{sp}(\CC^{2})\oplus\mathrm{inder}\oplus
(V\otimes\CC^{2})$ attached to $(V,\omega,T')$ is simple, with a contact grading $\mathfrak g_{-2}\oplus\dots\oplus\mathfrak g_{2}$ and
$\mathfrak g_{\pm1}\cong V$; $\mathfrak g$ is not of type $A$ or $C$; and $X$ is its subadjoint variety. In particular $X$ is smooth.
\end{theorem}

\begin{proof}
\emph{The Lie algebra.} By Proposition~\ref{prop:F4} and \cite[Thm.~4.7]{Eld07}, $[xyz]=T'(x,y,z)+\omega(x,z)y+\omega(y,z)x$ makes $V$ a
symplectic triple system, and \cite[Thm.~4.4]{Eld07} gives the $\ZZ/2$-graded Lie algebra $\mathfrak g=\mathfrak{sp}(\CC^{2})\oplus\mathrm{inder}
\oplus(V\otimes\CC^{2})$, with $d_{x,y}=[xy\,\cdot\,]$ and odd bracket $[x\otimes u,y\otimes v]=\langle u|v\rangle d_{x,y}+
\omega(x,y)\gamma_{u,v}$, where $\langle\,|\,\rangle$ is a symplectic form on $\CC^{2}$ and $\gamma_{u,v}=\langle u|\cdot\rangle v+\langle
v|\cdot\rangle u$. Elduque's theorem gives the Lie algebra; we show it is simple. Let $I\ne0$ be an ideal. It is stable under
$\operatorname{ad}h$, $h=\mathrm{diag}(1,-1)\in\mathfrak{sp}_{2}$, whose eigenvalues are even on $\mathfrak{sp}_{2}\oplus\mathrm{inder}$ and
odd on $V\otimes\CC^{2}$; so $I$ is $\ZZ/2$-graded, and as an $\mathfrak{sp}_{2}$-module $I=(I\cap\mathfrak{sp}_{2})\oplus(I\cap\mathrm{inder})
\oplus W'\otimes\CC^{2}$. If $W'=0$, the even part of $I$ acts trivially on $V\otimes\CC^{2}$, where $\mathfrak{sp}_{2}\oplus\mathrm{inder}$
acts faithfully, so $I=0$. So $W'\ne0$. For $w\in W'$, $y\in V$ with $\omega(w,y)\ne0$ and $e\in\CC^{2}$, the bracket $[w\otimes e,y\otimes e]=\omega(w,y)\gamma_{e,e}$
lies in $I$, and the $\gamma_{e,e}$ span $\mathfrak{sp}_{2}$; so $\mathfrak{sp}_{2}\subset I$, hence
$V\otimes\CC^{2}\subset I$ and $\mathrm{inder}=\mathrm{span}\,d_{x,y}\subset I$.

\emph{The grading.} Write $\CC^{2}=\langle e_{1},e_{2}\rangle$ with $\langle e_{1}|e_{2}\rangle=1$ and $h(e_{1})=e_{1}$. The eigenvalues of
$\operatorname{ad}h$ give a grading with $\mathfrak g_{0}=\CC h\oplus\mathrm{inder}$, $\mathfrak g_{1}=V\otimes e_{1}$, $\mathfrak g_{-1}=V\otimes
e_{2}$ and $\mathfrak g_{\pm2}=\CC\gamma_{e_{1},e_{1}},\CC\gamma_{e_{2},e_{2}}$, of contact type. It is the contact grading by the coroot of the
highest root: choose a Cartan subalgebra containing $h$ and a positive system for which $h$ is dominant; then $\theta(h)=\max_{\alpha}
\alpha(h)=2$, so $\mathfrak g_{\theta}=\mathfrak g_{2}$, and $h\in[\mathfrak g_{2},\mathfrak g_{-2}]=\CC\theta^{\vee}$ with $\theta(h)=2$
gives $h=\theta^{\vee}$ (see also \cite[\S1]{KY04}). Here $\mathfrak g_{00}=\mathrm{inder}$, the centralizer of $\mathfrak{sp}(\CC^{2})=
\mathfrak{sl}_{2}(\theta)$, so $G_{00}$ is the group $H$ of \S\ref{sec:setting}; it is reductive, as the centralizer of a semisimple
subalgebra. We identify $V$ with $\mathfrak g_{1}$ by $x\mapsto x\otimes e_{1}$; then $[x\otimes e_{1},y\otimes e_{1}]=\omega(x,y)\,
\gamma_{e_{1},e_{1}}$, and the automorphism $1\otimes s$ of $\mathfrak g$, with $s\in\mathrm{Sp}(\CC^{2})$ exchanging $e_{1}$ and $e_{2}$ up to
sign, identifies $\mathfrak g_{1}$ with $\mathfrak g_{-1}$, symplectically up to a scalar.

\emph{Identifying $X$.} For $x\in V$, $[\gamma_{e_{2},e_{2}},x\otimes e_{1}]=-2\,x\otimes e_{2}$ and $[x\otimes e_{1},x\otimes e_{2}]=d_{x,x}$,
so $(\operatorname{ad}(x\otimes e_{1}))^{2}\mathfrak g_{-2}=0$ if and only if $d_{x,x}=0$, and $\mathcal F=\{[x]:d_{x,x}=0\}$. For $p\in X$, the
proof of Proposition~\ref{prop:I1} gives $T(\hat p,\hat p,v)=\frac\kappa6\,\omega(\hat p,v)\,\hat p$, so
\[
d_{\hat p,\hat p}(v)=T'(\hat p,\hat p,v)+2\,\omega(\hat p,v)\,\hat p=-2\,\omega(\hat p,v)\,\hat p+2\,\omega(\hat p,v)\,\hat p=0 :
\]
$X\subset\mathcal F$. (This is the tangent cone of Lemma~\ref{lem:TCX} read in the Lie algebra: the condition that the tangent cone of
$\tau(X)$ at $[x]$ be $2\,\mathcal H_{x}$, with the constant $\kappa$, is the equation $d_{x,x}=0$.) So $\mathcal F\ne\emptyset$, and
Theorem~\ref{thm:KY} applies. If $\mathcal F$ were reducible, the irreducible $n$-dimensional $X$ would be one of the linear spaces
$\PP(\mathfrak s_{i})$, contradicting nondegeneracy. So $\mathcal F$ is irreducible, smooth of dimension $n$, and a single $H$-orbit, and
$X=\mathcal F$, being closed, irreducible and of the same dimension. In particular $X$ is smooth.

\emph{The subadjoint variety.} The orbit $X$ is closed, so by Borel's fixed point theorem a Borel subgroup of the reductive group
$H$ fixes a point $[x]\in X$, and $x$ is a highest weight vector. The $H$-submodule of $\mathfrak g_{1}$ it generates is irreducible, and it
contains $\hat X=H\cdot\CC x$, which spans $\mathfrak g_{1}$ as $X$ is nondegenerate. So $\mathfrak g_{1}$ is an irreducible $H$-module. This
excludes type $A$, where $\mathfrak g_{1}$ is the sum of two $H$-modules of dimension $n+1$, and type $C$, where $H=\mathrm{Sp}(\mathfrak
g_{1})$ is transitive on $\PP(\mathfrak g_{1})\ne X$ (see \cite[Rem.~B3 and Appendix]{KY04}). So $\mathfrak g$ is not of type $A$ or $C$, and
$X$, a closed $H$-orbit in the irreducible $H$-module $\mathfrak g_{1}\cong\mathfrak g_{-1}$, is the orbit of the highest weight line: the
subadjoint variety of Definition~\ref{def:subadjoint}.
\end{proof}

\begin{proof}[Proof of Theorem~1]
Let $X$ be as in Theorem~1. By Lemma~\ref{lem:dualdefect}(1), $\Hess F_{p}\ne0$ at a general point $p$, so Propositions~\ref{prop:semicont}
and~\ref{prop:leaf}(3) give $\codeg X\ge\codeg X_{F}\ge4$. If $\codeg X=4$, Theorem~\ref{thm:curv} shows that $X$ is a subadjoint variety, and
in particular smooth. Conversely, a subadjoint variety satisfies the hypotheses of Theorem~1 and has codegree four
(Proposition~\ref{prop:jordan}).
\end{proof}

\begin{corollary}
\label{cor:lowdim}
An irreducible, linearly nondegenerate Legendrian curve of codegree four, possibly singular, is the twisted cubic. An irreducible Legendrian
surface, respectively threefold, of codegree four that is smooth or whose dual variety is a hypersurface is $\PP^{1}\times\PP^{1}$ embedded by
$\OO(1,2)$, respectively $\PP^{1}\times\PP^{1}\times\PP^{1}$ embedded by $\OO(1,1,1)$.
\end{corollary}

\begin{proof}
For a curve that is not a line, $F_{p}\ne0$ at a general point, so $\Hess F_{p}\ne0$ and $X^{*}$ is a hypersurface
(Lemma~\ref{lem:dualdefect}(1)). The subadjoint varieties of dimensions $1$, $2$, $3$ are those of $\mathfrak g_{2}$, $\mathfrak{so}_{7}$ and
$\mathfrak{so}_{8}$ (Table~\ref{tab:magic}).
\end{proof}

\begin{remark}[Cubic forms and a second proof]
\label{rem:secondproof}
For smooth $X$ there is a second proof of Theorem~1, through the cubic form $F_{p}$ and along the lines of \cite{Ye93c}; it is given in
\cite[Thm.~1.7, \S6]{Ye26b}. In brief, codegree four passes from $X$ to $X_{F}$ and makes the multiplicative Legendre transform of $F_{p}$ a cubic form
(Proposition~\ref{prop:semicont}, Corollary~\ref{cor:mlt}); the theorem of Etingof, Kazhdan and Polishchuk \cite[Thm.~3.10]{EKP}, \cite{CS} then identifies
$F_{p}$, and Hwang's recognition theorem \cite[Thm.~1.2]{Hwa24} identifies $X$. That proof uses the classification of cubic forms and the smoothness of
$X$, both of which the proof above avoids.

Conversely, Theorem~1 gives a new proof of the theorem of Etingof, Kazhdan and Polishchuk: \emph{a cubic form $F$ on $\CC^{n}$ with
$\Hess F\ne0$ whose multiplicative Legendre transform is a cubic form is, up to a linear change of variables and a scalar, the norm of a
semisimple cubic Jordan algebra.} Indeed, $X_{F}$ is an irreducible Legendrian variety, linearly nondegenerate because a linear relation among
the $\partial_{i}F$ would lie in the kernel of $\Hess F$, and its dual variety is a hypersurface by Lemma~\ref{lem:dualdefect}(1), the cubic
form at every chart point being $F$. By Corollary~\ref{cor:mlt}, $\codeg X_{F}=4$, so $X_{F}$ is a subadjoint variety by Theorem~1, and $F$,
its cubic form at a chart point, is that of a subadjoint variety, listed in Table~\ref{tab:magic}. This uses neither the classification of
cubic forms nor that of Severi varieties. It does use, in its last step, the identification of the cubic forms of the subadjoint varieties with
Jordan norms (Table~\ref{tab:magic}), which is obtained case by case from the classification of simple Lie algebras. Another route
replaces Theorem~1 by a direct proof that $X_{F}$ is smooth and homogeneous when $f_{*}$ is a cubic form \cite[Prop.~4.4]{Ye26b}.
\end{remark}

\begin{remark}[Questions]
\label{rem:questions}
(1) If the hypothesis in~(b) is dropped, linear nondegeneracy must be assumed instead, since a degenerate Legendrian variety is a cone (proof of
Lemma~\ref{lem:dualdefect}(1)) and Theorem~1 fails for cones. Write $V=\CC e\oplus V_{0}\oplus\CC f$ with $\omega(e,f)=1$ and $V_{0}$ orthogonal
to $e$ and $f$, and let $C\subset\PP(V_{0})\cong\PP^{3}$ be a Legendrian twisted cubic. The cone $Y\subset\PP^{5}$ over $C$ with vertex $[e]$ is an
irreducible Legendrian surface, its embedded tangent spaces $\CC e\oplus\hat T_{p}\hat C$ being Lagrangian; it is singular at $[e]$ and lies in the
hyperplane $\PP(e^{\omega})$. Its tangent variety is the cone over $\tau(C)$ with vertex $[e]$, so $Y^{*}$ has codimension two and
$\codeg Y=\codeg C=4$, but $Y$ is not a subadjoint variety. The cone over a subadjoint variety of dimension $n-1$ gives such an example in
$\PP^{2n+1}$ for every $n\ge2$. We do not know whether Theorem~1 holds for singular, linearly nondegenerate $X$ without the hypothesis that $X^{*}$
be a hypersurface. For the Perazzo variety of
Remark~\ref{rem:perazzo}, whose dual variety has dimension $9$ in $\PP^{11}$, a numerical count of the tangent hyperplanes in a general net gives
$\deg X_{F}^{*}=12$ for each of three independent random nets. This suggests that it is not a
counterexample, but it is numerical evidence, not a certified degree computation.

(2) Theorem~1 answers the Legendrian part of the question on codegree four; what remains is the classification of the non-Legendrian smooth
varieties of codegree four and their relation to the subadjoint varieties. The Legendrian condition cannot be dropped from
the characterization after Theorem~1: the rational normal scroll $S(1,3)\subset\PP^{5}$, the Hirzebruch surface $\mathbb F_{2}$ embedded by
$C_{0}+3f$, is smooth, nondegenerate and of codegree four, but it is Legendrian for no symplectic form. Indeed, its directrix is a line
$\ell$, and Lagrangian tangent planes along $\ell$ would lie in the four-dimensional space $\hat\ell^{\omega}$, whereas the embedded tangent
planes of $S(1,3)$ along $\ell$ span $\CC^{6}$.
\end{remark}

\section{One apparent double point}
\label{sec:OADP}

\subsection{Background on OADP varieties}
Let $X\subset\PP^{2n+1}$ be an irreducible, secant non-defective variety of dimension $n$. The number $\adp(X)$ of secant lines of $X$
through a general point of $\PP^{2n+1}$ is its \emph{number of apparent double points}: projected from a general point to $\PP^{2n}$, $X$
acquires exactly $\adp(X)$ double points. The varieties with $\adp(X)=1$, the \emph{OADP varieties}, are those for which a general point of
$\PP^{2n+1}$ lies on a unique secant line, that is, a general vector of the affine cone is, up to order, uniquely the sum of two vectors of
$\hat X$; they are the extreme case of identifiability for secant varieties.

The notion goes back to Severi, who classified the smooth OADP surfaces in $\PP^{5}$; his argument had a gap, later filled by Russo, and Edge
produced two infinite series of OADP varieties in every dimension; see the introduction of \cite{CMR}. The rational normal cubic is the only
OADP curve. Ciliberto, Mella and Russo classified the smooth OADP varieties of dimension at most three \cite{CMR} (for Legendrian varieties
Corollary~\ref{cor:OADP} needs no restriction on the dimension), and Ciliberto and Russo
studied the general case \cite{CR11}, in connection with Bronowski's conjecture that $X$ has one apparent double point as soon as its
projection from a general tangent space is birational onto $\PP^{n}$. OADP varieties also arise algebraically: the twisted cubics over rank
three Jordan algebras are OADP varieties, and through them the OADP varieties three-covered by twisted cubics correspond to rank three Jordan
algebras and to quadro-quadric Cremona transformations \cite{PR}. By \cite[Cor.~26]{LM07} the smooth ones are exactly the subadjoint varieties.

For Legendrian varieties the symplectic form ties the secant geometry of $X$ to its dual variety, since $\omega$ identifies $\tau(X)$ with
$X^{*}$. Theorem~2 makes this quantitative: the codegree is at most four times the number of apparent double points, so that with
the lower bound of Theorem~1 the OADP condition pins down the codegree, and the equality case of Theorem~1 then identifies $X$. The bound comes from a single
function on the secant incidence, the chord function, introduced in \S\ref{sec:chordfunction}.

\subsection{Assumptions on \texorpdfstring{$X$}{X}}
Throughout this section $X\subset\PP(V)=\PP^{2n+1}$, $n\ge1$, is a smooth, irreducible Legendrian variety, not a linear space, and $\hat T_{x}=\hat T_{x}\hat X$
for $x\in X$. Recall from \S\ref{sec:setting} that $\omega$ identifies $\tau(X)$ with $X^{*}$.

\subsection{The secant incidence and the chord function}
\label{sec:chordfunction}
Let $X^{[2]}=\Hilb^{2}X$, smooth and irreducible of dimension $2n$; near the diagonal it is the quotient by the exchange of factors of the blow-up of
$X\times X$ along the diagonal. Over $X^{[2]}$ let $S\subset V\otimes\OO_{X^{[2]}}$ be the rank-two bundle whose fibre at $\zeta$ is the linear span of the
subscheme $\zeta$: $\CC\hat x\oplus\CC\hat y$ for $\zeta=\{x,y\}$ reduced, and $\CC\hat x\oplus\CC\,d\hat x(w)$ for $\zeta$ the point $x$ with tangent
direction $w$. The \emph{secant incidence} is $I=\PP(S)$, smooth and irreducible of dimension $2n+1$. A point of $I$ is a pair $(\zeta,[v])$ with
$\zeta\in X^{[2]}$ and $0\ne v\in S_{\zeta}\subset V$, and the \emph{chord map} is
\[
\Phi\colon I\to\PP(V),\qquad \Phi(\zeta,[v])=[v];
\]
for $\zeta=\{x,y\}$ reduced, $\Phi(\zeta,[a\hat x+b\hat y])=[a\hat x+b\hat y]$. Thus $\Phi$ is the restriction of the second projection to
$I=\{(\zeta,p)\in X^{[2]}\times\PP(V):p\in\PP(S_{\zeta})\}$; it maps the fibre $\PP(S_{\zeta})$ isomorphically onto the secant line of $\zeta$, or onto its
tangent line when $\zeta$ is non-reduced, and $\Phi^{*}\OO_{\PP(V)}(1)=\OO_{\PP(S)}(1)$. Its image is $\Sec(X)$. Let $D_{2}\subset X^{[2]}$ be the divisor of non-reduced subschemes and
$I_{\Delta}=\PP(S|_{D_{2}})$. The fibre of $I_{\Delta}$ over $(x,w)$ is the tangent line of $X$ at $x$ in the direction $w$; these lines sweep
$\PP(\hat T_{x})$, so $\Phi(I_{\Delta})=\tau(X)$.

\begin{lemma}
\label{lem:secbasic}
The variety $X$ is secant non-defective, $\tau(X)\cong X^{*}$ is an irreducible hypersurface, and $\deg\Phi=\adp(X)$.
\end{lemma}

\begin{proof}
By Lemma~\ref{lem:dualdefect}(2), $X$ is secant non-defective, $\Sec(X)=\PP(V)$. By the theorem of Fulton and Hansen \cite{FH79}, \cite[Ch.~I, Thm.~1.4]{Zak93}, for smooth irreducible $X$
either $\tau(X)=\Sec(X)$, or $\dim\tau(X)=2\dim X$ and $\dim\Sec(X)=2\dim X+1$; here $\dim\tau(X)\le2n<2n+1=\dim\Sec(X)$, so $\tau(X)$ is a
hypersurface, irreducible since $X$ is. As $X$ is nondegenerate (Lemma~\ref{lem:dualdefect}(2)) of codimension $n+1\ge2$, a general secant line meets
$X$ in exactly two points by the trisecant lemma \cite[Prop.~2.6]{CC02}; so the trisecant lines form a family of dimension at most $2n-1$, sweeping a set
of dimension at most $2n$, and the tangent lines sweep the hypersurface $\tau(X)$. Hence every secant line through a general point of $\PP(V)$ meets $X$ in
two points, and the points of $I$ over a general point correspond to the secant lines through it.
\end{proof}

\begin{definition}
\label{def:chordfunction}
For $\zeta=\{x,y\}$ reduced and $v\in S_{\zeta}$, write $v=a\hat x+b\hat y$ and put $\chi(v)=\big(ab\,\omega(\hat y,\hat x)\big)^{2}$, the \emph{chord function}.
\end{definition}

Rescaling $\hat x$ by $\lambda$ divides $a$ by $\lambda$ and multiplies $\omega(\hat y,\hat x)$ by $\lambda$, and exchanging $x$ and $y$ changes the
sign of $ab\,\omega(\hat y,\hat x)$; so $\chi$ is well defined. It is a quartic form in $(a,b)$, hence a holomorphic section of
$\OO_{\PP(S)}(4)=\Phi^{*}\OO_{\PP(V)}(4)$ over the part of $I$ lying over reduced subschemes.

\begin{lemma}
\label{lem:chordlocal}
$\chi$ extends to a holomorphic section of $\Phi^{*}\OO_{\PP(V)}(4)$ over $I$, vanishing along $I_{\Delta}$.
\end{lemma}

\begin{proof}
Near a point of $D_{2}$ over $x_{0}\in X$ choose coordinates $u$ on $X$ centred at $x_{0}$ and a holomorphic lift $u\mapsto\hat x(u)$. Write a nearby
pair as $\{m+hw,\,m-hw\}$ with $w=(1,w_{2},\dots,w_{n})$ (in the proof of Lemma~\ref{lem:chordetale} the $u$ are the Darboux coordinates $x$). Then $(m,w_{2},\dots,w_{n},h)$ are coordinates on the blow-up of $X\times X$ along the
diagonal, the exchange is $h\mapsto-h$, and $(m,w_{2},\dots,w_{n},\varepsilon)$, $\varepsilon=h^{2}$, are coordinates on $X^{[2]}$. The vectors
$A=\frac12\big(\hat x(m+hw)+\hat x(m-hw)\big)$ and $B=\frac1{2h}\big(\hat x(m+hw)-\hat x(m-hw)\big)$ are even in $h$, hence holomorphic in $\varepsilon$, and at
$\varepsilon=0$ equal $\hat x(m)$ and $d\hat x_{m}(w)$; so they frame $S$ near $D_{2}$. For $v=\lambda A+\mu B$ one has $v=a\,\hat x(m-hw)+b\,\hat x(m+hw)$ with
$ab=\frac14\big(\lambda^{2}-\mu^{2}h^{-2}\big)$. Let $\Omega(h)=\omega\big(\hat x(m+hw),\hat x(m-hw)\big)$; it is odd in $h$, and
$\Omega'(0)=2\,\omega\big(d\hat x_{m}(w),\hat x(m)\big)=0$ because $\hat x(m)$ and $d\hat x_{m}(w)$ lie in the Lagrangian subspace $\hat T_{m}$. So
$\Omega=h^{3}\psi$ with $\psi$ holomorphic in $(m,w,\varepsilon)$, and
\[
\chi=\big(ab\,\Omega\big)^{2}=\tfrac1{16}\,\varepsilon\,\big(\lambda^{2}\varepsilon-\mu^{2}\big)^{2}\psi^{2},
\]
holomorphic and divisible by $\varepsilon$, a local equation of $I_{\Delta}$.
\end{proof}

In the Darboux chart \eqref{eq:darboux}, $\omega\big(\hat\jmath_{f}(s),\hat\jmath_{f}(t)\big)$ is linear in $f$, and for a cubic form $F$ it equals $F(s-t)$
(for $F=x^{3}$, $(s-t)^{3}$). Hence, centred at $m$ with $\hat x=\hat\jmath_{f}$, $\psi(m,w,0)=\frac43\,f'''_{m}(w,w,w)$, where $f'''_{m}=6F_{m}$ is the third derivative
of $f$ at $m$.

\begin{lemma}
\label{lem:chordetale}
The chord map $\Phi$ is \'etale, hence a local analytic isomorphism, at the generic point of $I_{\Delta}$, and $\chi$ vanishes to order exactly
one there.
\end{lemma}

\begin{proof}
Use the coordinates $(m,w_{2},\dots,w_{n},\varepsilon)$ on $X^{[2]}$ near $D_{2}$ and the frame $A,B$ of $S$ from the proof of
Lemma~\ref{lem:chordlocal}, and let $(\lambda,\mu)$ be the coordinates on the fibres of $S$ in this frame. The chord map then lifts to the affine cone
over $\PP(V)$ as
\begin{gather*}
\Psi\colon(m,w_{2},\dots,w_{n},\varepsilon,\lambda,\mu)\longmapsto\lambda\,A(m,w,\varepsilon)+\mu\,B(m,w,\varepsilon)\in V,\\
\Phi\big([\lambda A+\mu B]\big)=[\Psi],
\end{gather*}
a map between spaces of the same dimension $n+(n-1)+1+2=2n+2$, homogeneous of degree one in $(\lambda,\mu)$. So $\Phi$ is \'etale at a point of $I$
where $\det d\Psi\ne0$. We compute at $\varepsilon=0$ in the Darboux chart centred at $m$, where $\hat x=\hat\jmath_{f}$. Then
$A=\hat x(m)+\frac\varepsilon2\,d^{2}\hat x(w,w)+O(\varepsilon^{2})$ and $B=d\hat x(w)+\frac\varepsilon6\,d^{3}\hat x(w,w,w)+O(\varepsilon^{2})$, and in the blocks
$(a\,|\,z\,|\,\zeta\,|\,\beta)$ the columns of $d\Psi$ are
\[
\begin{array}{ll}
\partial_{\lambda}:\ (1\,|\,0\,|\,0\,|\,0), & \partial_{\mu}:\ (0\,|\,w\,|\,0\,|\,0),\\[2pt]
\partial_{m_{i}}:\ \big(0\,|\,\lambda\,e_{i}\,|\,\mu\,f'''_{m}(e_{i},w,\cdot)\,|\,0\big), & \partial_{w_{j}}:\ (0\,|\,\mu\,e_{j}\,|\,0\,|\,0)\quad(j\ge2),\\[2pt]
\partial_{\varepsilon}:\ \big(0\,|\,0\,|\,\ast\,|\,-\tfrac\mu6f'''_{m}(w,w,w)\big).
\end{array}
\]
The $\beta$-row has a single entry, in the $\partial_{\varepsilon}$ column, and the $a$-row a single entry, in the $\partial_{\lambda}$ column. Expanding first
along these two rows removes those columns; in the remaining matrix the $\zeta$-rows vanish outside the $\partial_{m}$ columns, so it is block-triangular, and
\[
\det d\Psi=\pm\tfrac16\,\mu^{2n}\,\det f'''_{m}(w,\cdot,\cdot)\;f'''_{m}(w,w,w).
\]
For general $m$, $\Hess F_{m}\ne0$ (Lemma~\ref{lem:dualdefect}(2)), so for general $(w,\mu)$ this is nonzero and $\Phi$ is \'etale there, hence a local analytic isomorphism. At such a
point $\psi\ne0$ and $\mu\ne0$, so $\chi$ vanishes to order one along $\varepsilon=0$.
\end{proof}

Lemma~\ref{lem:chordetale} is not used in the proof of Theorem~2; it is used in Remark~\ref{rem:OADPquartic}(3).

\begin{remark}
\label{rem:nonlegendrian}
The Lagrangian condition enters only through $\Omega'(0)=0$. For $X^{n}\subset\PP^{2n+1}$ that is not Legendrian, so that $\omega(d\hat x(w),\hat x)\not\equiv0$,
$\Omega=h\psi$ and the same computation gives a simple pole of $\chi$ along $I_{\Delta}$. For instance the quintic del Pezzo surface in $\PP^{5}$ has one apparent
double point \cite{CMR} and codegree $12>4$, so by Theorem~2, as $12>4\cdot1$, it is Legendrian for no symplectic form. Independently, a smooth Legendrian surface satisfies
$2c_{2}+2c_{1}H-c_{1}^{2}=3H^{2}$ (from $0\to T^{*}_{X}(2)\to N_{X}\to\OO_{X}(2)\to0$; equivalently, its codegree is $3c_{2}-c_{1}^{2}$ \cite[Prop.~18]{LM07}), and the
quintic del Pezzo surface gives $19\ne15$.
\end{remark}

\subsection{The chord norm and the proof of Theorem 2}

\begin{proposition}[The chord norm]
\label{prop:chordnorm}
Let $d=\adp(X)$ and let $Q_{X}$ be the reduced equation of $\tau(X)$. The norm of $\chi$ along $\Phi$ extends to a nonzero form $N_{X}$ of degree
$4d$ on $V$, that is $0\ne N_{X}\in H^{0}(\PP(V),\OO(4d))$, and $Q_{X}\mid N_{X}$.
\end{proposition}

\begin{proof}
Let $d=\deg\Phi=\adp(X)$ (Lemma~\ref{lem:secbasic}). Let $B\subset\PP(V)$ be the set over which $\Phi$ has a
positive-dimensional fibre; its preimage is a proper closed subset of $I$, so $\dim B\le2n-1$. Over $U=\PP(V)\smallsetminus B$, $\Phi$ is proper and
quasi-finite, hence finite, and flat, both spaces being smooth of the same dimension. The norm $N(\chi)$ along $\Phi$ is therefore a section of $\OO_{U}(4d)$ (Lemma~\ref{lem:chordlocal}), and it
extends to a form of degree $4d$ on $V$, as $B$ has codimension at least two. It is not zero: $\omega$ does not vanish on $\hat X\times\hat X$, since
otherwise the span of $\hat X$ would be isotropic and $X$ degenerate, contrary to Lemma~\ref{lem:dualdefect}(2); so $\chi\not\equiv0$ on the irreducible $I$. Its value at $v\in U$ is the
determinant of multiplication by $\chi$ on the fibre algebra, which vanishes as soon as $\chi$ vanishes at a point of the fibre. Over a general
point of $\tau(X)=\Phi(I_{\Delta})$, which is not contained in $B$, the fibre meets $I_{\Delta}$, where $\chi=0$. So $N_{X}:=N(\chi)$ vanishes on the irreducible hypersurface
$\tau(X)$, and $Q_{X}\mid N_{X}$.
\end{proof}

\begin{proof}[Proof of Theorem~2]
By Proposition~\ref{prop:chordnorm}, $\codeg X=\deg\tau(X)=\deg Q_{X}\le\deg N_{X}=4\adp(X)$.
\end{proof}

\begin{proof}[Proof of Corollary~\ref{cor:OADP}]
(1)$\Rightarrow$(3): the subadjoint varieties have one apparent double point \cite[Exs.~2.1, 2.4, 2.9]{CMR} (the twisted cubic, the
Edge varieties $\PP^{1}\times\mathbb Q^{n-1}$ and the four exceptional ones), \cite{KY04}, \cite[Prop.~8.16]{LM06}. (3)$\Rightarrow$(2): by Lemma~\ref{lem:secbasic} and Theorem~2, $X^{*}$ is a hypersurface of degree at
most four, and at least four by Theorem~1. (2)$\Rightarrow$(1) is Theorem~1.
\end{proof}

\begin{remark}[Smoothness in Theorem~2]
\label{rem:singC}
In Theorem~2, smoothness cannot be dropped, or weakened to normality. Let $F$ be the Segre cubic, the restriction of $x_{0}^{3}+\dots+x_{5}^{3}$ to the
hyperplane $\sum x_{i}=0$. Its osculating variety $X_{F}\subset\PP^{11}$ (\S\ref{sec:osc}) is a singular Legendrian variety of dimension five with rational
singularities, in particular normal, and $\codeg X_{F}=34>24=4\adp(X_{F})$ \cite[Thm.~1.5]{Ye26b}.
\end{remark}

\begin{remark}[The OADP case]
\label{rem:OADPquartic}
\leavevmode
\begin{enumerate}
\item If $\adp(X)=1$, then $\Phi$ is birational and $\chi$ descends to a quartic form $\chi_{X}$ on $V$ vanishing on $\tau(X)$; by Theorems~1
and~2, $\codeg X=4$, so $\chi_{X}$ is a nonzero multiple of $Q_{X}$. Explicitly, for a subadjoint variety, Lemma~\ref{lem:TCX} and
Proposition~\ref{prop:I1} give $Q(a\hat x+b\hat y)=\kappa\,\omega(\hat x,\hat y)^{2}a^{2}b^{2}$ for general $x,y\in X$, so $\chi_{X}=Q/\kappa$: on
secant lines, Freudenthal's quartic is the chord function. This is the rank-one calculus of Freudenthal triple systems \cite{Fer72}; for the
twisted cubic, $\chi_{X}$ is the discriminant of binary cubics. In particular, equality holds in Theorem~2 for the subadjoint varieties.
\item For $n=1$ the inequality of Theorem~2 holds for every smooth nondegenerate curve in $\PP^{3}$, by Castelnuovo's bound (for degree $r$ and
genus $g$ it reads $3g\le(r-1)(r-3)$), so Theorem~2 has Legendrian content only for $n\ge2$.
\item Off $\{ab=0\}$, $\Phi$ fails to be a local isomorphism at a reduced pair only if $\hat T_{x}\cap\hat T_{y}\ne0$ (Terracini's lemma), and by
Lemma~\ref{lem:chordetale} it is a local isomorphism at the generic point of $I_{\Delta}$. As $U$ is simply connected, purity of the branch locus shows
that $\adp(X)=1$ if and only if $\Phi$ is unramified in codimension one over $U$.
\end{enumerate}
\end{remark}

\begin{remark}[Chords and smoothings of pairs of lines]
\label{rem:Fu}
The chord function has a meaning on a contact manifold. Let $Z$ be a contact Fano manifold with $b_{2}(Z)=1$, not a projective space, of
dimension $2n+3$, let $z\in Z$ be general with VMRT $X_{z}\subset\PP(L^{\perp}_{z})$, and let $x\ne y$ in $X_{z}$, with lines $\ell_{x},\ell_{y}$
through $z$. By \cite[Lemma~4.2, Prop.~4.3]{Fu26}, the nodal conic $\ell_{x}\cup\ell_{y}$ deforms to smooth conics $C$ with $TC\cong L|_{C}$ and
$N_{C/Z}\cong\OO_{C}(1)^{2n+2}$ as soon as $\hat T_{x}\oplus\hat T_{y}=L^{\perp}_{z}$ and $\omega(\hat x,\hat y)\ne0$; the second condition says that
$\chi$ does not vanish on the chord $\overline{xy}$ away from $x$ and $y$. Suppose $X_{z}$ is irreducible, so that the results of this section apply to
it, and let $v\in\PP(L^{\perp}_{z})$ lie off the hypersurface $\{N_{X_{z}}=0\}$ of Proposition~\ref{prop:chordnorm} and off the branch locus of
$\Phi$. Then $\chi$ does not vanish on the fibre of $\Phi$ over $v$, and $\Phi$ is a local isomorphism there; so each of the $\adp(X_{z})$ secant lines
through $v$ joins two points $x,y$ with $\omega(\hat x,\hat y)\ne0$ and, by Terracini's lemma, $\hat T_{x}\oplus\hat T_{y}=L^{\perp}_{z}$
(Remark~\ref{rem:OADPquartic}(3)). Each of them gives a pair of lines through $z$ that smooths to conics. When $X_{z}$ is a subadjoint variety,
$\{N_{X_{z}}=0\}$ is the quartic $\tau(X_{z})$ (Remark~\ref{rem:OADPquartic}(1)). This remark is not used in the proofs; its role is explained in
Remark~\ref{rem:LSreduction}.
\end{remark}

\section{The quaternionic-K\"ahler interpretation}
\label{sec:QK}

This section relates Theorems~1 and~3 to the curvature of quaternionic-K\"ahler manifolds and to \cite{SPL}. There it is derived from
the proof of the LeBrun--Salamon conjecture proposed in that paper that the curvature quartic $W$ of a positive quaternionic-K\"ahler manifold whose
twistor space has Picard group $\ZZ L$ is a holomorphic, nowhere vanishing section whose zero locus at every point $z$ is $\tau(X_{z})=X_{z}^{*}$, so
that the VMRT has codegree four \cite[Cor.~13.9]{SPL}; nothing here depends on that claim. Whether, conversely, every smooth Legendrian variety of
codegree four is the VMRT of an adjoint variety is \cite[Question~13.10]{SPL}, and Theorem~1 answers it independently of \cite{SPL}. The section makes two points. First (\S\ref{sec:symcase}), on a Wolf space the curvature quartic is the quartic of
\S\ref{sec:curvproof} in all its guises, and $W$ is holomorphic (\S\ref{sec:lebrungen}). Second (\S\ref{sec:wolfcodeg4}), conversely, the
quartic of every Legendrian variety of codegree four is the curvature quartic of a Wolf space (Corollary~\ref{cor:curvquartics}).

\subsection{The curvature quartic}
\label{sec:lebrungen}

Let $M$ be a positive quaternionic-K\"ahler manifold of dimension $4(n+1)$, a Riemannian manifold with holonomy in $Sp(n+1)Sp(1)$ and
positive scalar curvature. Locally
$T_{\CC}M=E\otimes H$, with $E$ and $H$ complex vector bundles of ranks $2n+2$ and $2$ carrying symplectic forms $\omega_{E}$, $\omega_{H}$,
$g=\omega_{E}\otimes\omega_{H}$, and the curvature is
\begin{equation}
\label{eq:QKcurv}
R=\rho_{0}R_{0}+R_{E},\qquad R_{E}\in S^{4}E,
\end{equation}
with $\rho_{0}$ a constant multiple of the scalar curvature, $R_{0}$ the curvature of quaternionic projective space, and $R_{E}$ the
\emph{quaternionic Weyl curvature} \cite{Ale68,Salamon82}. Multiplying $g$ by a constant $\lambda>0$ does not change the Levi-Civita
connection, so $R$ and $R_{E}$ are unchanged as $(1,3)$-tensors, while $R_{0}$, which is linear in $g$, is multiplied by $\lambda$ and
$\rho_{0}$ by $\lambda^{-1}$; the curvature quartic below is therefore determined by $M$ up to a nonzero constant factor, and its zero sets
do not depend on the scale. The manifold is locally isometric to $\HH P^{n+1}$ with a constant multiple of its standard metric if and only if
$R_{E}=0$ \cite{Salamon82}. Its twistor space $Z$ is the $\PP^{1}$-bundle of compatible complex structures, a
complex contact manifold of dimension $2n+3$ with contact distribution $L^{\perp}\subset TZ$ and contact line bundle $L=TZ/L^{\perp}$
\cite{Salamon82}. A point $z$ over $o\in M$ is a line $h_{z}\subset H_{o}$, and $L^{\perp}_{z}\cong E_{o}\otimes h_{z}^{*}$. Through this
identification $R_{E}(o)$ becomes a quartic form $W_{z}$ on $L^{\perp}_{z}$ with values in $L_{z}^{2}$, the \emph{curvature quartic} at $z$,
and the $W_{z}$ form a section $W$ of $S^{4}L^{\perp*}\otimes L^{2}$; we follow the conventions of \cite[\S2.6]{SPL}. This section
is in general only smooth: by Salamon's description of the complex structure of $Z$, it is holomorphic if and only if $\nabla R_{E}=0$
\cite[\S1.2]{SPL}, that is, if and only if $M$ is locally symmetric. At every $z$, $W_{z}$ and the equation of the dual variety $X_{z}^{*}$ of the
VMRT are quartic forms on the same space $L^{\perp}_{z}$, so they can always be compared pointwise. What needs more is an argument that treats $W$
as a holomorphic section over $Z$, to be compared with the holomorphic invariants of the contact structure, such as $z\mapsto X_{z}^{*}$, as $z$
varies: this is available only when $M$ is locally symmetric. In general the holomorphic object is the curvature $R_{E}^{\CC}$ of LeBrun's
metric on the space of conics $M_{\CC}$ \cite{LeB89}, \cite[\S2.4]{SPL}, which restricts to $R_{E}$ on the real slice $M$; at a conic $C$ and a
point $z\in C$ it gives the quartic $W^{\CC}([C],z)$ on $L^{\perp}_{z}$, holomorphic in $([C],z)$ \cite[\S2.6]{SPL}.

The \emph{Wolf spaces} are the compact quaternionic-K\"ahler symmetric spaces, one for each compact simple Lie group \cite{Wolf65}; their
twistor spaces are the adjoint varieties \cite{Wolf65,Bea98}. The LeBrun--Salamon conjecture \cite{LS94} asserts that every
positive quaternionic-K\"ahler manifold is a Wolf space; proofs have been proposed in the recent preprints \cite{OAI26,HLW26,SPL}, see also
\cite{Fu26}. Nothing in this paper depends on them.

\subsection{The curvature quartic of a Wolf space}
\label{sec:symcase}

For $\mathfrak g$ not of type $A$ or $C$, the $H$-invariant quartic forms on $V=\mathfrak g_{-1}$ form a line, spanned by \emph{Freudenthal's
quartic} $Q$: for the four exceptional algebras the invariant algebra is generated in degree four \cite[\S5.2]{LM01}; for $\mathfrak g_{2}$ the
invariants of binary cubics are generated by the discriminant; and for $\mathfrak{so}_{n+5}$, by the first fundamental theorem for $SO_{n+1}$,
the invariants on $\CC^{2}\otimes\CC^{n+1}\ni e_{1}\otimes u_{1}+e_{2}\otimes u_{2}$ are polynomials in the Gram matrix $(q(u_{i},u_{j}))$, on
which $SL_{2}$ acts by congruence, so the only invariant quartic is its determinant. Since $X_{z}$ is $H$-stable and $H$ is connected and
semisimple, the equation $Q_{X_{z}}$ of the quartic hypersurface $X_{z}^{*}$ (Proposition~\ref{prop:jordan}) is $H$-invariant; so
$Q=Q_{X_{z}}$ up to a scalar, and $\{Q=0\}=\tau(X_{z})=X_{z}^{*}$. For $\mathfrak f_{4},\mathfrak e_{6},\mathfrak e_{7},\mathfrak e_{8}$ this is
Freudenthal's original invariant \cite{Fre54}, and Mukai calls it the discriminant of $X_{z}$ \cite[(3.6), Ex.~3.8]{Muk98}.
Explicitly, take a cubic chart of $X_{z}$ at a point, with cubic form the norm $N$ of $J$, identify $J^{*}$ with $J$ by $\mathrm{Tr}$,
and write the coordinates $(a,z,\zeta,\beta)$ of Section~\ref{sec:dualchart} on $V=\CC\oplus J\oplus J\oplus\CC$ as $(a,x,y,b)$. By
Proposition~\ref{prop:cylinder}(2) and Corollary~\ref{cor:mlt}, with $f_{*}=N$ (proof of Proposition~\ref{prop:jordan}), the reduced equation of
$\tau(X_{z})$ is $a^{-2}\big(C^{2}-4N(\Theta)\big)$, and expanding with the adjoint identity $(x^{\#})^{\#}=N(x)\,x$ gives
\begin{equation}
\label{eq:FQ}
Q(a,x,y,b)=\big(ab+\mathrm{Tr}(x,y)\big)^{2}+4a\,N(y)-4b\,N(x)-4\,\mathrm{Tr}(x^{\#},y^{\#}),
\end{equation}
Freudenthal's quartic invariant of $\CC\oplus J\oplus J\oplus\CC$ \cite{Fre54}, \cite[\S5]{LM01}. For $J=\CC$, with $N(x)=x^{3}$ and $\mathrm{Tr}(x,y)=3xy$, so that $x^{\#}=x^{2}$, it is the
discriminant of binary cubics. It is also the quartic norm of the Freudenthal triple system that Proposition~\ref{prop:F4} builds from
$X_{z}$: $Q(v)=-\frac{\kappa}{12}\,\omega(\varphi'(v),v)$ for $v\in V$. So the quartic is determined by the cubic form of $X_{z}$ at a single point.

\begin{proposition}[The curvature quartic is Freudenthal's quartic]
\label{prop:magicquartic}
Let $M$ be a Wolf space other than $\HH P^{n+1}$ and $\Gr_{2}(\CC^{n+3})$, with twistor space the adjoint variety $Z=G/P$ of $\mathfrak g$.
Then $H^{0}(Z,S^{4}L^{\perp*}\otimes L^{2})$ is one-dimensional, spanned by the $G$-invariant section whose value at $z$ is $Q$, and
$W=c\,Q$ with $c\ne0$. In particular $\{W_{z}=0\}=\tau(X_{z})=X_{z}^{*}$.
\end{proposition}

\begin{proof}
Let $U=S^{4}\mathfrak g_{-1}^{*}\otimes\mathfrak g_{-2}^{\otimes2}$, the fibre at $z$, a $P$-module on which the unipotent radical acts
trivially. By Frobenius reciprocity, $\mathrm{Hom}_{G}(V',H^{0}(Z,G\times_{P}U))\cong\mathrm{Hom}_{P}(V',U)$ for an irreducible $G$-module
$V'$ of highest weight $\lambda'$. A $P$-map $V'\to U$ kills $\mathfrak g_{>0}V'$, and $\theta^{\vee}$ acts on $V'/\mathfrak g_{>0}V'$, the
lowest piece of $V'$, by $-\langle\lambda',\theta^{\vee}\rangle$, and on $U$ by $4-4=0$. As $\theta^{\vee}$ is a positive combination of all
the simple coroots and $\lambda'$ is dominant, $\lambda'=0$. So $h^{0}=\dim U^{P}=\dim U^{G_{0}}$. Since $\mathrm{Lie}(H)$ is the kernel of the character of $\mathfrak g_{0}$
on $\mathfrak g_{2}$, $\mathfrak g_{0}=\CC\theta^{\vee}\oplus\mathrm{Lie}(H)$, so $G_{0}=\exp(\CC\theta^{\vee})\cdot H$, and $\exp(\CC\theta^{\vee})$ acts trivially
on $U$; hence $h^{0}=\dim(S^{4}V^{*})^{H}=1$.

The tensor $R_{E}$ is invariant under the isometry group $G_{u}$ of $M$, a compact real form of $G$, so $W$ is a $G_{u}$-invariant
section. Its value $W_{z}$ is invariant under the stabilizer of $z$ in $G_{u}$, a compact real form of $G_{0}$, hence, by Zariski density,
under $G_{0}$; so $W_{z}\in U^{G_{0}}=\CC Q$, and $W$ is a multiple of the invariant section, in particular holomorphic. Finally $W\ne0$,
because $R_{E}\ne0$ for a Wolf space other than $\HH P^{n+1}$. This is also part of \cite[Remark~11.10]{SPL}; the argument above uses only
the invariance of $R_{E}$, not the main theorem of \cite{SPL}.
\end{proof}

So on a Wolf space the curvature, the dual variety of the VMRT and Freudenthal's quartic are one quartic, reached from four
directions: from Riemannian geometry as the quaternionic Weyl curvature at a point; from projective geometry as the equation of
$X_{z}^{*}=\tau(X_{z})$ \cite{Zak04}; from the magic square as Freudenthal's quartic invariant of $V$ \cite{Fre54,LM01}; and from the Freudenthal
triple system $(V,\omega,T')$ of Proposition~\ref{prop:F4} as its quartic norm, whose zero set is the largest of the varieties of Kaji and
Yasukura, $V_{3}=\{W_{z}=0\}$ (\S\ref{sec:curvproof}). Their flag
\[
X_{z}=V_{1}\subset V_{2}=\operatorname{Sing}\{W_{z}=0\}\subset V_{3}=\{W_{z}=0\}\subset\PP(L^{\perp}_{z})
\]
is the rank stratification of this triple system: $X_{z}$ consists of its elements of rank
one, Ferrar's strictly regular elements \cite{Fer72}, $V_{2}$ and $V_{3}$ of those of rank at most two and three, and a general element has rank four.
In particular the VMRT, the singular locus of its dual variety and the zero set of the curvature form one flag. Taking the variety
of lines through a point twice carries the Wolf space down to a Severi variety, as in \cite[Remark~13.11]{SPL}:
\[
\setlength{\arraycolsep}{3pt}
\begin{array}{ccccccc}
M & \xrightarrow{\ \text{\scriptsize twistor}\ } & Z\subset\PP(\mathfrak g) & \xrightarrow[\text{\scriptsize through }z]{\ \text{\scriptsize lines}\ }
& X_{z}\subset\PP(V) & \xrightarrow[\text{\scriptsize through }p]{\ \text{\scriptsize lines}\ } & Y_{p}\subset\PP(T_{p}X_{z})\\[3pt]
R_{E} & & W & & W_{z}=c\,Q & & F_{p}=N
\end{array}
\]
For $\mathfrak f_{4},\mathfrak e_{6},\mathfrak e_{7},\mathfrak e_{8}$, $Y_{p}$ is the Severi variety $\mathbb A\PP^{2}\subset\PP(J_{3}(\mathbb A))$, the
elements of rank one of $J_{3}(\mathbb A)$ \cite[\S\S1.1, 4.1]{LM01}, \cite{Ye93}. For any Legendrian variety, the variety of lines through a general
point is the base locus of the second fundamental form \cite[Thm.~16]{LM07}, which is the singular locus of the cubic hypersurface $\{F_{p}=0\}$
\cite[Cor.~15]{LM07}, Lemma~\ref{lem:fundforms}(2); here $F_{p}=N$, so $Y_{p}=\operatorname{Sing}\{N=0\}$. The steps can be reversed: by \eqref{eq:FQ} the cubic form at one point determines the quartic, and by Theorem~3 the quartic determines the Wolf space.

\subsection{From codegree four to curvature}
\label{sec:wolfcodeg4}

Let $\langle\,|\,\rangle$ be a symplectic form on $\CC^{2}$, and give $V\otimes\CC^{2}$ the symmetric form $g(x\otimes u,y\otimes v)=
\omega(x,y)\langle u|v\rangle$. For $X$ as in Section~\ref{sec:curvproof}, with $T'=-\frac{12}{\kappa}T$, put
\begin{equation}
\label{eq:RX}
\begin{aligned}
R_{X}(x\otimes u,y\otimes v)(z\otimes w)={}&-\langle u|v\rangle\big(T'(x,y,z)+\omega(x,z)y+\omega(y,z)x\big)\otimes w\\
&-\omega(x,y)\,z\otimes\big(\langle u|w\rangle v+\langle v|w\rangle u\big).
\end{aligned}
\end{equation}
Without the term $T'$ this is the curvature $R_{0}$ of the complexification of $\HH P^{n+1}$, with the convention $R(A,B)C=-[[A,B],C]$;
lowered with $g$, the term in $T'$ is $\frac{12}{\kappa}\langle u|v\rangle\langle w|s\rangle\,Q_{X}(x,y,z,t)$, a totally symmetric quartic
tensored with $\langle\,|\,\rangle^{2}$, the type of the quaternionic Weyl curvature in \eqref{eq:QKcurv}.

\begin{proof}[Proof of Theorem~3]
The excluded Wolf spaces are those of types $C$ and $A$. For any other Wolf space $M$, $Z$ is the adjoint variety of a simple $\mathfrak g$
not of type $A$ or $C$, and $X_{z}$ is its subadjoint variety, an irreducible, linearly nondegenerate Legendrian variety whose dual variety is
a quartic hypersurface (Proposition~\ref{prop:jordan}); so the map is well defined, and $W_{z}$ is a nonzero multiple of the equation of
$X_{z}^{*}$ by Proposition~\ref{prop:magicquartic}. It is injective: the subadjoint varieties of non-isomorphic simple Lie algebras are not
projectively equivalent (Table~\ref{tab:magic}; for $n=6,9,15,27$ an exceptional subadjoint variety has the same dimension as $\PP^{1}\times\mathbb Q^{n-1}$, and they are
distinguished by their Picard numbers, one and two), and $\mathfrak g$ determines the Wolf space \cite{Wolf65}. It is surjective by Theorem~1.

The proof of Theorem~1 constructs the inverse directly. Let $\mathfrak g=\mathfrak k\oplus(V\otimes\CC^{2})$, $\mathfrak k=\mathfrak{sp}(\CC^{2})
\oplus\mathrm{inder}$, be the Lie algebra of Theorem~\ref{thm:curv}, and $K\subset\mathrm{Int}(\mathfrak g)$ the connected subgroup with Lie
algebra $\mathfrak k$. By the bracket, the curvature of the complex symmetric space $\mathrm{Int}(\mathfrak g)/K$ is
\[
-[[x\otimes u,y\otimes v],z\otimes w]=-\langle u|v\rangle\,[xyz]\otimes w-\omega(x,y)\,z\otimes\gamma_{u,v}(w)=R_{X},
\]
since $[xyz]=T'(x,y,z)+\omega(x,z)y+\omega(y,z)x$. The $K$-module $V\otimes\CC^{2}$ is irreducible, $V$ being an irreducible module for
$\mathrm{inder}$ and $\CC^{2}$ for $\mathfrak{sp}(\CC^{2})$; so the $K$-invariant metric is unique up to scale, and equal to $g$. The compact
real form of this symmetric space, obtained from a compact real form of $\mathfrak g$ stable under the involution that is $+1$ on $\mathfrak k$
and $-1$ on $V\otimes\CC^{2}$, is the Wolf space of $\mathfrak g$. Its curvature quartic is the term in $T'$ of \eqref{eq:RX}, a nonzero
multiple of $Q_{X}$.
\end{proof}

\begin{corollary}[Curvature quartics]
\label{cor:curvquartics}
Let $(V,\omega)$ be a symplectic vector space of dimension $2n+2$, $n\ge1$, and $Q$ a nonzero quartic form on $V$. Then $Q$ is, for some conformal
symplectic isomorphism $V\cong L^{\perp}_{z}$, a nonzero multiple of the curvature quartic $W_{z}$ of a Wolf space other than $\HH P^{n+1}$ and
$\Gr_{2}(\CC^{n+3})$ if and only if $\{Q=0\}=\tau(X)$ for an irreducible Legendrian variety $X\subset\PP(V)$ of codegree four; and then $Q$ is a
nonzero multiple of $Q_{X}$.
\end{corollary}

\begin{proof}
If $Q$ is a multiple of $W_{z}$, then $\{Q=0\}=\tau(X_{z})=X_{z}^{*}$ by Proposition~\ref{prop:magicquartic}, and $X_{z}$ is an irreducible Legendrian
variety of codegree four. Conversely, if $\{Q=0\}=\tau(X)$ with $X$ of codegree four, then $Q$, of degree four with irreducible zero set of degree
four, is a nonzero multiple of the reduced equation $Q_{X}$, and Theorem~3 gives a Wolf space with $W_{z}$ a nonzero multiple of $Q_{X}$.
\end{proof}

\begin{remark}[A pointwise analogue of the LeBrun--Salamon conjecture]
\label{rem:LSpoint}
\label{rem:discriminant}
An algebraic curvature tensor $R$ on a vector space $U$ is the curvature of a symmetric space if and only if $R(\xi,\eta)\cdot R=0$ for all
$\xi,\eta\in U$; then $\mathrm{span}\{R(\xi,\eta)\}\oplus U$ is a Lie algebra, and the symmetric space is Cartan's. For $R_{X}$ this condition is
Freudenthal's identity \cite[Thm.~4.7]{Eld07}. In the setting of \cite[\S2.4]{SPL}, $V\otimes\CC^{2}$ is the tangent space at a conic $C$ of
LeBrun's space of conics $M_{\CC}$ of the twistor space, and for an adjoint variety the curvature of LeBrun's metric there is $R_{X_{z}}$, with
$z\in C$. So Theorems~1 and~3 give a pointwise algebraic analogue of the LeBrun--Salamon conjecture: at one conic
$[C]\in M_{\CC}$ and one point $z\in C$, a Legendrian variety $X_{z}$ whose dual variety is a quartic hypersurface makes $R_{X_{z}}$ the
curvature of a symmetric space, and the curvature of a Wolf space at one point determines the Wolf space. The same algebra appears in the work
of Mukai, who recovers the simple Lie algebra from the discriminant of a symmetric Legendre variety \cite[Thm.~A, Thm.~3.7]{Muk98}, and of
Yasukura, who shows that a de Rham irreducible quaternionic-K\"ahler manifold is locally symmetric if and only if its curvature is a symplectic
triple system at every point \cite[Thm.~3.2]{Yas93}. The proof of Theorem~1 runs the other way: there is no manifold and no symmetry to begin
with, and Freudenthal's identity is derived from codegree four.
\end{remark}

\subsection{Homogeneity of contact Fano manifolds}
\label{sec:twocriteria}

\begin{corollary}
\label{cor:contactfano}
Let $Z$ be a contact Fano manifold with $b_{2}(Z)=1$, not a projective space, and $X_{z}$ its VMRT at a general point $z$.
\begin{enumerate}
\item If $X_{z}$ has no linear irreducible component and $X_{z}^{*}$ is a hypersurface of degree four, then $Z$ is homogeneous: it is the
adjoint variety of a simple Lie algebra not of type $A$ or $C$.
\item If $X_{z}$ is irreducible, then $Z$ is homogeneous if and only if $\codeg X_{z}=4$, if and only if $\adp(X_{z})=1$.
\end{enumerate}
\end{corollary}

\begin{proof}
(1) Let $z$ be a general point and $X_{z}\subset\PP(L^{\perp}_{z})\cong\PP^{2n+1}$, $n=(\dim Z-3)/2$, the VMRT. By \cite[Thm.~3.1]{Buc10}, in the corrected form
\cite[On Theorem~3.1]{Buc21}, $X_{z}$ is a smooth Legendrian variety, and distinct lines through $z$ have distinct tangent directions. The original
statement \cite[Thm.~3.1(iii)]{Buc10} also asserted that each irreducible component of $X_{z}$ is linearly nondegenerate; the erratum \cite{Buc21}
withdraws this, and we do not use it. Nor do we use the irreducibility of $X_{z}$ stated in \cite[Thm.~1.1]{Keb05}, whose proof has a gap
\cite[Remark~3.2]{Buc10}. The components $X_{1},\dots,X_{k}$ are disjoint, as $X_{z}$ is smooth, and
each is a smooth, irreducible Legendrian variety, not a linear space by hypothesis. By Lemma~\ref{lem:dualdefect}(2) and Theorem~1, each $X_{i}^{*}$
is a hypersurface of degree at least four, and $X_{z}^{*}$ is their union. The $X_{i}^{*}$ are distinct by biduality, so $4=\codeg X_{z}\ge4k$. Hence $k=1$, and by Theorem~1
$X_{z}$ is a subadjoint variety. By Mok's recognition
theorem \cite{Mok08} and its extension by Hong and Hwang to all rational homogeneous spaces associated to a long simple root \cite{HH08}, a
contact Fano manifold whose VMRT at a general point is projectively equivalent to a subadjoint variety is homogeneous (see \cite[\S1]{Hwa24}), and the homogeneous contact Fano manifolds with $b_{2}=1$ other than projective spaces are these adjoint varieties
\cite{Bea98}. This proves (1).

(2) If $X_{z}$ is irreducible, it is a smooth, irreducible Legendrian variety, linearly nondegenerate since the tangent directions of the lines
through $z$ span the contact hyperplane \cite[Thm.~4.4]{Keb01}; so it is not a linear space. If $\adp(X_{z})=1$, then $\codeg X_{z}=4$ by
Corollary~\ref{cor:OADP}, and $Z$ is homogeneous by (1). Conversely, if $Z$ is homogeneous, $X_{z}$ is a subadjoint variety, with codegree four and
one apparent double point (Corollary~\ref{cor:OADP}).
\end{proof}

\begin{remark}[Two Legendrian criteria and the LeBrun--Salamon conjecture]
\label{rem:LSreduction}
For the twistor space $Z$ of a positive quaternionic-K\"ahler manifold $M$, Corollary~\ref{cor:contactfano} turns the conclusion of the
LeBrun--Salamon conjecture into a property of one Legendrian variety, the VMRT $X_{z}$. Each criterion needs a hypothesis that projective geometry
alone does not supply. In~(1), linear components must be excluded: a Lagrangian linear space contained in $\tau(X_{1})$ but disjoint from a
subadjoint component $X_{1}$ would leave the dual variety unchanged, and we do not know whether this can occur. Smooth, linearly nondegenerate
Legendrian varieties with linear components do exist: for $V=U\oplus U^{*}$ with its standard symplectic form and $\nu\colon U\to U^{*}$ symmetric
and nondegenerate, the Lagrangian subspaces $\{(u,t\,\nu(u))\}$ for $k\ge2$ distinct values of $t$ form one with $k$ components. One expects linear components to occur
only when $b_{2}(Z)>1$, as for $\PP(T^{*}\PP^{n+2})$, the twistor space of $\Gr_{2}(\CC^{n+3})$; for $b_{2}(Z)=1$, a reducible VMRT forces a divisor
swept by non-standard lines and ruled by linear spaces \cite[Thms.~1.3, 1.4]{BKK22}, but no contradiction is known. In~(2), $X_{z}$ must be
irreducible. The secant condition is linked to the conics of $Z$ by Remark~\ref{rem:Fu}, which is where the recently proposed proofs
(\S\ref{sec:lebrungen}) supply their input. A proof of either criterion directly on the VMRT, under its hypothesis, would give an independent proof
of the conjecture; we leave this open.
\end{remark}

\end{document}